\documentclass[12pt,a4paper]{amsart}
\usepackage[T1]{fontenc}
\usepackage{lmodern,needspace,aliascnt}
\usepackage[expansion=false]{microtype}
\usepackage[margin=27mm,headheight=14pt]{geometry}
\usepackage{amsmath,amssymb,mathtools,mathrsfs,booktabs,longtable,array}
\usepackage{xcolor}
\usepackage[colorlinks=true,linkcolor=blue!40!black,citecolor=blue!40!black,urlcolor=blue!40!black]{hyperref}
\hypersetup{
  pdftitle={Strongly Positively Curved Homotopy Spheres from Quaternionic Gluing},
  pdfsubject={Riemannian geometry and topology of homotopy spheres},
  pdfkeywords={strongly positive curvature, homotopy spheres, quaternionic gluing, modified curvature operator, plumbing, Gromoll filtration}
}
\usepackage[nameinlink,noabbrev]{cleveref}
\newtheorem{mainthm}{Theorem}

\newtheorem{theorem}{Theorem}[section]
\newaliascnt{proposition}{theorem}
\newtheorem{proposition}[proposition]{Proposition}
\aliascntresetthe{proposition}
\newaliascnt{lemma}{theorem}
\newtheorem{lemma}[lemma]{Lemma}
\aliascntresetthe{lemma}
\newaliascnt{corollary}{theorem}
\newtheorem{corollary}[corollary]{Corollary}
\aliascntresetthe{corollary}
\theoremstyle{remark}
\newaliascnt{remark}{theorem}

\aliascntresetthe{remark}
\crefname{mainthm}{Theorem}{Theorems}
\Crefname{mainthm}{Theorem}{Theorems}
\crefname{theorem}{Theorem}{Theorems}
\Crefname{theorem}{Theorem}{Theorems}
\crefname{proposition}{Proposition}{Propositions}
\Crefname{proposition}{Proposition}{Propositions}
\crefname{lemma}{Lemma}{Lemmas}
\Crefname{lemma}{Lemma}{Lemmas}
\crefname{corollary}{Corollary}{Corollaries}
\Crefname{corollary}{Corollary}{Corollaries}
\crefname{remark}{Remark}{Remarks}
\Crefname{remark}{Remark}{Remarks}
\numberwithin{equation}{section}
\newcommand{\R}{\mathbb R}
\newcommand{\Q}{\mathbb Q}
\newcommand{\Z}{\mathbb Z}
\newcommand{\HH}{\mathbb H}
\newcommand{\Id}{\operatorname{Id}}
\newcommand{\Ad}{\operatorname{Ad}}
\newcommand{\Hess}{\operatorname{Hess}}
\newcommand{\tr}{\operatorname{tr}}
\newcommand{\scal}{\operatorname{scal}}
\newcommand{\sgn}{\operatorname{sign}}
\newcommand{\im}{\operatorname{im}}
\newcommand{\coker}{\operatorname{coker}}
\newcommand{\ord}{\operatorname{ord}}
\newcommand{\Diff}{\operatorname{Diff}}
\newcommand{\SO}{\operatorname{SO}}
\newcommand{\Sp}{\operatorname{Sp}}
\newcommand{\PL}{\operatorname{PL}}
\newcommand{\HS}{\mathrm{HS}}
\newcommand{\op}{\mathrm{op}}
\newcommand{\bB}{\mathfrak b}
\newcommand{\eps}{\varepsilon}
\newcommand{\Ahat}{\widehat A}
\newcommand{\pair}[2]{\langle #1,#2\rangle}
\DeclareMathOperator{\arsinh}{arsinh}
\title[Strongly positively curved homotopy spheres]{Strongly Positively Curved Homotopy Spheres\\from Quaternionic Gluing}

\author{Kefeng Liu}
\address[K. Liu]
{Mathematical Sciences Research Center,\newline Chongqing University of Technology, Chongqing 400054, China}
\email{kefengliu@cqut.edu.cn}

\author{Ziran Liu}
\address[Z. Liu]
{Shanghai Institute for Mathematics and Interdisciplinary Sciences (SIMIS), Shanghai, 200433, China}
\address[Z. Liu]
{Research Institute of Intelligent Complex Systems, Fudan University, Shanghai, 200433, China}
\email{zliu@simis.cn}

\author{Shing-Tung Yau}
\address[S.-T. Yau]
{Yau Mathematical Sciences Center, Tsinghua University, Beijing, 100084, China}
\email{styau@mail.tsinghua.edu.cn}

\subjclass[2020]{Primary 53C20; Secondary 57R55, 57R60, 55Q45}
\keywords{Strongly positive curvature, homotopy sphere, quaternionic gluing, modified curvature operator, plumbing, Gromoll filtration}
\begin{document}
\begin{abstract}
We construct strongly positively curved metrics on homotopy spheres. The construction applies to compatible quaternionic attaching maps and combines estimates for the modified curvature operator of connection metrics with a gluing theorem preserving strict lower bounds. It realizes the rank-three Milnor--Novikov plumbing image and all homotopy spheres in dimensions seven, eight, and thirteen; in dimensions nine and ten it realizes exactly the classes with vanishing real Dirac index. It also gives an order-two fifteen-sphere and an order-three twenty-three-sphere that do not bound parallelizable manifolds. 
\end{abstract}
\maketitle

\section{Introduction and Main Results}
\label{sec:intro}

We construct strongly positively curved metrics on homotopy spheres by extending the two-disk construction of He, Liu and Yau \cite{HLY7} for homotopy seven-spheres. The disks are Riemannian quotients of a connection metric and a doubly warped product metric. Estimates for their modified curvature operators, together with a gluing theorem preserving strict lower bounds, establish strong positivity.

A metric $g$ has \emph{strongly positive curvature} if there is a smooth four-form $\omega$ for which the modified curvature operator $R_g+\omega$ is positive definite on $\Lambda^2TM$. This condition, studied by Bettiol--Mendes \cite{BMpositive} following Thorpe \cite{Thorpe}, implies positive sectional curvature because a four-form vanishes on the square of a decomposable bivector. Extending the two-disk method therefore requires estimates on all bivectors, including the cross terms between horizontal, mixed, and vertical components.

In dimensions at least five, every homotopy sphere is obtained by gluing two standard disks along a boundary diffeomorphism. We work with attaching maps determined by orthogonal quaternionic actions. Their explicit form allows us to identify the resulting smooth structures as well as construct the metrics.

\subsection{Compatible transitions}
Let $V$ be an oriented Euclidean space of dimension $n\geq5$, and fix an orthogonal representation
\[
\rho:S^3\longrightarrow\SO(V).
\]
We identify $S^3$ with the unit quaternions. Write $S(V)$ and $D(V)$ for the unit sphere and disk. Suppose smooth maps $a,b:S(V)\to S^3$ satisfy
\begin{equation}
\label{eq:equivariance}
a(\rho(q)x)=qa(x)q^{-1},\qquad b(\rho(q)x)=b(x).
\end{equation}
They determine attaching diffeomorphisms
\[
\sigma_a(x)=\rho(a(x)^{-1})x,\qquad L_b(x)=\rho(b(x))x.
\]
The map $\sigma_a$ is the reentrance map associated with $a$ \cite{DPR,Speranca}. The two maps commute and preserve orientation, as shown in Section~\ref{sec:quotient}. For a fixed $\rho$, denote their respective images in the group $\Theta_n$ of oriented homotopy $n$-spheres by $\mathcal S_c(\rho)$ and $\mathcal S_i(\rho)$. We use the convention
\[
\Sigma_f=D^n\cup_f(-D^n)
\]
for an orientation-preserving map $f:S^{n-1}\to S^{n-1}$.

\Needspace{13\baselineskip}
\begin{mainthm}\label{thm:A}
For every fixed $\rho$ and every pair satisfying \eqref{eq:equivariance}, the homotopy sphere
\[
\Sigma_{\rho,a,b}=D(V)\cup_{L_b\sigma_a}(-D(V))
\]
admits a smooth metric $g$ and a smooth four-form $\omega$ with
\[
(R_g+\omega)(\xi,\xi)\geq c|\xi|_g^2
\quad\text{for all }\xi\in\Lambda^2T\Sigma_{\rho,a,b},
\qquad c>0.
\]
Consequently every element of $\mathcal S_c(\rho)+\mathcal S_i(\rho)$ admits strongly positive curvature.
\end{mainthm}

When $b\equiv1$, the quotient $\Sigma_{\rho,a,1}$ is a star homotopy sphere. Galaz-Garc\'ia proved that every such sphere admits positive sectional curvature for arbitrary orthogonal $\rho$ \cite[Theorem~2.2]{GGinfinite}, \cite[Remark~4.4]{GG810}. Theorem~\ref{thm:A} gives strong positivity on these spheres and allows a second, invariant transition for the same representation.

The construction uses the unit sphere bundle of a rank-four Euclidean bundle with transition
\[
v_S=a(x)v_Nb(x)^{-1}.
\]
A free auxiliary $S^3$-action has quotient $\Sigma_{\rho,a,b}$. Over the southern cap, we use a connection metric with squared fiber radius $r^2=\eps e^{\eps\varphi}$. A four-form cancels the leading indefinite term in the mixed diagonal block; the modified operator then has positive vertical and mixed lower bounds of order $\eps^{-1}$ and $\eps$, respectively. Over the northern disk, an explicit doubly warped metric controls the entire exterior square of the quotient-horizontal space. The two boundary metrics agree, and the sum of their outward second fundamental forms is positive definite.

The rescaled modified curvature operator has a Schur complement that characterizes a uniform weighted lower bound for the chosen four-form. This criterion relates the required concavity of $\varphi$ to the connection curvature and its horizontal derivative. The construction also applies smoothly to compact families of compatible transitions, giving metrics and modifying forms on the vertical tangent bundle of the resulting sphere bundle.

\subsection{Gluing modified curvature operators}
We use the following gluing theorem. Our convention for the outward second fundamental form is
\[
B(Y,Z)=\pair{\nabla_Yn_{\rm out}}{Z}
\]
where $n_{\rm out}$ is the outward unit normal.

\begin{mainthm}\label{thm:B}
Let $(M_-,g_-)$ and $(M_+,g_+)$ have the same dimension at least two and compact boundaries, with induced metrics $h_\pm$ and outward second fundamental forms $B_\pm$. Suppose smooth four-forms $\omega_\pm$ satisfy
\[
R_{g_\pm}+\omega_\pm>c\,\Id
\]
for a fixed $c\in\R$. If a boundary diffeomorphism $\phi$ satisfies
\[
h_-=\phi^*h_+,\qquad B_-+\phi^*B_+\geq0,
\]
then $M_-\cup_\phi M_+$ admits a smooth metric $g$ and a smooth four-form $\omega$ with $R_g+\omega>c\,\Id$. The two tensors agree with the given tensors outside any prescribed neighborhood of the gluing hypersurface.
\end{mainthm}

The proof interpolates the tangential metric, estimates the radial and tangential curvature blocks, and smooths the metric and its modifying four-form with the same kernel. Strict curvature inequalities allow a small boundary perturbation when the sum of the second fundamental forms is only semidefinite. The argument also gives versions for compact families and compact group actions. It follows the collar constructions of Reiser--Wraith \cite[Theorem A(i) and Corollary B]{RW}, for sectional curvature, and Schlichting \cite[Theorem 1.2]{Schlichting}, for curvature operators with arbitrarily small loss, while controlling the full modified operator.

\subsection{Smooth structures}
The marked construction realizes the Milnor--Novikov pairing
\[
\sigma_{p,3}:\pi_p\SO(3)\otimes\pi_3\SO(p)\longrightarrow\Theta_{p+4}.
\]

\begin{mainthm}\label{thm:C}
For every $p\geq5$, every element in $\im\sigma_{p,3}$ admits strongly positive curvature. All these elements are realized by compatible transitions for the representation $\R^{p-4}\oplus\HH^2$.
\end{mainthm}

The proof identifies the attaching map with a disk commutator in a fixed oriented chart, thereby determining the sphere's oriented diffeomorphism class in $\Theta_{p+4}$.

\begin{corollary}\label{cor:low}
Every smooth homotopy sphere in dimensions seven, eight, and thirteen admits strongly positive curvature. In dimensions nine and ten, a homotopy sphere admits strongly positive curvature if and only if its real spin Dirac index
$\alpha:\Theta_n\to KO_n(\mathrm{pt})$ vanishes.
\end{corollary}

\begin{center}
\begin{tabular}{@{}cccc@{}}
\toprule
$n$&$\Theta_n$&Classes realized&Number\\
\midrule
$7$&$\Z/28$&all&$28$\\
$8$&$\Z/2$&all&$2$\\
$9$&$(\Z/2)^3$&$\ker\alpha$&$4$\\
$10$&$\Z/6$&$\ker\alpha$&$3$\\
$13$&$\Z/3$&all&$3$\\
\bottomrule
\end{tabular}
\end{center}
The counts are oriented and include the standard sphere. The necessity of $\alpha=0$ follows from the positive-scalar-curvature obstruction \cite{Hitchin}; the corresponding general simply connected existence theorem for positive scalar curvature is due to Stolz \cite{Stolz}.

Let $p_j:\Theta_j\to\coker J_j$ be the Kervaire--Milnor map, where $J_j:\pi_j\SO\to\pi_j^S$ is the stable $J$-homomorphism. Its kernel is $bP_{j+1}$, the subgroup of spheres bounding parallelizable $(j+1)$-manifolds \cite{KM}. Use the stable classes $\eta,\nu,\epsilon,\kappa$ in degrees $1,3,8,14$ and the three-primary classes $\alpha_1,\beta_1$ in degrees $3,10$ \cite{Toda,Ravenel}. The symbol $\alpha_1$ is distinct from the real Dirac index. The generalized Eells--Kuiper invariant $\mu_m$ in dimension $4m-1$ is normalized in \eqref{eq:EK}.

\begin{corollary}\label{cor:nonbounding}
There are strongly positively curved homotopy spheres $\Sigma^{15}$ and $\Sigma^{23}$ such that
\[
\ord[\Sigma^{15}]=2,\qquad
p_{15}(\Sigma^{15})=[\eta\kappa]\neq0,\qquad
\mu_4(\Sigma^{15})=0,
\]
and
\[
\ord[\Sigma^{23}]=3,\qquad
p_{23}(\Sigma^{23})=\pm[\alpha_1\beta_1^2]\neq0.
\]
Neither sphere bounds a parallelizable manifold. Both nonzero elements of $\langle[\Sigma^{23}]\rangle$ admit strongly positive curvature.
\end{corollary}

Wang constructed the order-two class in dimension fifteen by plumbing and computed its normal invariant \cite[Proposition~3.6]{Wang}. Theorem~\ref{thm:C} gives strong positivity on this class, and Theorem~\ref{thm:plumbingmu} gives $\mu_4=0$. The thirteen- and twenty-three-dimensional assertions use a fixed family of disk diffeomorphisms and precomposition in the Gromoll filtration, together with the indicated three-primary products.

Combining Theorem~\ref{thm:A} with Galaz-Garc\'ia's characteristic-number formula \cite{GGinfinite}, we obtain at least
$496,1017,32704,65506,1048448$ oriented classes in dimensions
$11,15,19,23,27$, respectively, and exotic examples in every dimension
$n\geq11$ with $n\equiv3\pmod4$ and $n\not\equiv255\pmod{256}$. For $11\leq n<2^{16}$, Galaz-Garc\'ia's finite computation also covers $n\equiv255\pmod{256}$. In each of these exceptional dimensions, Corollary~\ref{cor:finite-range} gives at least $(n-1)/2$ unoriented exotic diffeomorphism types.

\subsection{Relation to earlier constructions}
Milnor's examples \cite{Milnor} initiated the study of exotic spheres. Gromoll--Meyer \cite{GM}, Grove--Ziller \cite{GZ}, and Goette--Kerin--Shankar \cite{GKS} established nonnegative sectional curvature on increasingly large classes of seven-spheres. Strongly nonnegative curvature for disk-bundle gluing constructions was proved by Bettiol--Mendes \cite{BMnonnegative}.

The explicit smooth models used here come from Dur\'an--P\"uttmann--Rigas \cite{DPR} and Speran\c ca \cite{Speranca}. He--Liu--Yau's two-disk construction \cite{HLY7} established positive sectional curvature on all seven-spheres. Its subsequent applications include the exotic eight-sphere and order-three ten-spheres \cite{GG810}, and the index-zero nine-spheres \cite{CDNZ,HLY9}. Chen--Deng--Ni \cite{CDN13} obtained positive sectional curvature on all homotopy thirteen-spheres using a Hopf factorization and plumbing construction. Our nine-dimensional identifications use the specific attaching maps computed in \cite{HLY9}. The smoothing-space comparison follows Crowley--Schick \cite{CS}, and the plumbing and filtration calculations use Wang \cite{Wang}.

The connection calculations and four-form cancellation in \cite{CDZ15,CDNZ} provide further ingredients for our operator estimates. We obtain strong positivity on both disks and preserve it through the gluing. The order-two fifteen-sphere in Corollary~\ref{cor:nonbounding} has nonzero normal invariant and vanishing $\mu_4$, which distinguishes it from the examples with nonzero characteristic invariants in \cite{CDZ15}. The thirteen- and twenty-three-dimensional examples arise from precomposition in the Gromoll filtration. For the characteristic-number families of \cite{GGinfinite}, our construction strengthens positive sectional curvature to strongly positive curvature.

\subsection{Conventions}
All disk comparisons use orientation-preserving markings. Composition of oriented attaching maps represents addition in $\Theta_n$. Homotopy groups are based; unstable products denote composition with the rightmost map applied first. The symbols $E,\Sigma^k,\Sigma^\infty$ denote suspension, iterated reduced suspension, and stabilization. A subscript $(\ell)$ denotes localization at the prime $\ell$. We use $\Psi_j:\Theta_j\to\pi_j(\PL/O)$ for the stable smoothing isomorphism. The map $\PL/O\to G/O$ records the normal invariant through the natural copy of $\coker J_j$ in $\pi_j(G/O)$ \cite{CS}.

Our curvature convention is
\[
R(X,Y)Z=\nabla_X\nabla_YZ-\nabla_Y\nabla_XZ-\nabla_{[X,Y]}Z,\qquad
R(X\wedge Y,Z\wedge W)=\pair{R(X,Y)W}{Z}.
\]
The unit sphere has curvature operator $\Id$. A four-form acts by
$\omega(X\wedge Y,Z\wedge W)=\omega(X,Y,Z,W)$. For a symmetric form $T$ on $\Lambda^2E$, let
\[
\bB(T)(X,Y,Z,W)=\tfrac13\bigl(T(X\wedge Y,Z\wedge W)+T(Y\wedge Z,X\wedge W)+T(Z\wedge X,Y\wedge W)\bigr).
\]
If $i$ is horizontal lift for a Riemannian submersion and
$A(X,Y)=\frac12[\widetilde X,\widetilde Y]^{\rm vert}$, the operator form of O'Neill's equation is \cite{ONeill,BMpositive}
\begin{equation}\label{eq:oneill}
R_B=i^*R_Mi+3A^*A-3\bB(A^*A).
\end{equation}
For a free isometric action of a compact group, an invariant modifying form gives
\begin{equation}\label{eq:quotientfourform}
\omega_B=i^*\omega_M+3\bB(A^*A),\qquad
R_B+\omega_B=i^*(R_M+\omega_M)i+3A^*A.
\end{equation}
Positivity on the entire exterior square of the horizontal space suffices.

The global form in \eqref{eq:quotientfourform} is defined using the smooth orthogonal horizontal projection $\mathsf H$. On the total space set
\begin{equation}\label{eq:basicfourform}
\widetilde\omega(Y_1,Y_2,Y_3,Y_4)
=\omega_M(\mathsf HY_1,\mathsf HY_2,\mathsf HY_3,\mathsf HY_4)
+3\bB(A^*A)(\mathsf HY_1,\mathsf HY_2,\mathsf HY_3,\mathsf HY_4).
\end{equation}
The submersion tensor $A$ is extended by horizontal projection in both inputs. Every tensor in this formula is invariant under the group, and $\widetilde\omega$ vanishes when one argument is vertical. Hence it is basic and equals the pullback of the smooth four-form $\omega_B$ in \eqref{eq:quotientfourform}. The formula extends to an invariant boundary and preserves any uniform lower bound on horizontal bivectors, since horizontal lift is an isometry.

Sections~\ref{sec:connection} and \ref{sec:filling} establish the two metric estimates. Section~\ref{sec:gluing} proves Theorem~\ref{thm:B}, and Section~\ref{sec:quotient} completes Theorem~\ref{thm:A}. The remaining sections identify the smooth classes. Appendix~\ref{app:dual} records the finite-dimensional dual criterion for a four-form correction.

\section{Modified curvature operators of connection metrics}
\label{sec:connection}

Let $(B,g_B)$ be compact, possibly with boundary, and let $(F,g_F)$ be a closed Riemannian manifold of dimension $k\geq2$. A compact Lie group $K$ acts isometrically on $F$. Fix a connection on a principal $K$-bundle $P\to B$, and give $E=P\times_KF$ the connection metric
\[
G=g_B+r^2g_F
\]
for a positive function $r$ on $B$. Write $H,V$ for the horizontal and vertical tangent bundles. The connection curvature $\Omega$ is a two-form on $B$ with values in vertical Killing fields. All its norms below use the fixed base metric and the \emph{unscaled} fiber metric.

\Needspace{18\baselineskip}
\begin{proposition}\label{prop:connection}
Suppose smooth four-forms satisfy
\[
R_B+\omega_B\geq\kappa\,\Id,\qquad
R_F+\omega_F\geq\mu\,\Id,\qquad \kappa,\mu>0.
\]
There is $\Lambda>0$, depending on the fixed connection, metrics, and $\kappa$, such that the following holds. For each fixed smooth $\varphi$ with $-\Hess\varphi\geq\Lambda g_B$, there is $\eps_0(\varphi)>0$ such that $r^2=\eps e^{\eps\varphi}$ gives strongly positive curvature whenever $0<\eps<\eps_0(\varphi)$. More precisely, a smooth four-form $\omega_G$ satisfies
\begin{equation}\label{eq:connectionbound}
(R_G+\omega_G)(\xi,\xi)\geq
\frac\kappa2|\xi_H|^2+\eps|\xi_M|^2+\frac{\mu}{8\eps}|\xi_V|^2
\end{equation}
for the orthogonal decomposition
$\xi=\xi_H+\xi_M+\xi_V\in\Lambda^2H\oplus(H\otimes V)\oplus\Lambda^2V$.
All norms in \eqref{eq:connectionbound} are for $G$.
\end{proposition}

We shall apply the proposition to a spherical cap. Averaging $\omega_F$ over $K$ preserves the lower bound, so we assume it is invariant.

\subsection{Curvature formulas}
Choose horizontal lifts $X_i$ of a base orthonormal frame and a fiber frame $e_a$ orthonormal for $g_F$. Set
\[
E_a=r^{-1}e_a,\qquad \vartheta=d\log r,\qquad
N=-r^{-1}\Hess r,
\]
and write
\[
\Omega_{ij}^a=\pair{\Omega(X_i,X_j)}{e_a},\qquad
T_{ijab}=\pair{\nabla^F_{e_a}\Omega(X_i,X_j)}{e_b}.
\]
The Killing-field property makes $T$ skew in $a,b$; it is also skew in $i,j$. Hence
\begin{equation}\label{eq:eta}
\eta(X_i,X_j,E_a,E_b)=-\tfrac12T_{ijab}
\end{equation}
defines a four-form of type $(2,2)$, extended by alternation and with all other types zero. In particular $\eta(X_i,E_a,X_j,E_b)=T_{ijab}/2$.
This prescription is global and independent of the local gauge. For horizontal
$X,Y$ and unscaled vertical $U,W$, its $(2,2)$ component is
\[
\eta(X,Y,U,W)=-\frac{r^2}{2}\,g_F(\nabla_U^F\Omega(X,Y),W).
\]
The horizontal--vertical splitting determines its alternating extension,
and the connection and fiber metric make it invariant under changes of frame.

Let $\mathcal B=\Omega^*\Omega$ on $\Lambda^2H$, so $\mathcal B_{ij,lm}=\sum_a\Omega_{ij}^a\Omega_{lm}^a$. In the pair-index convention $R_{ij,ab}=R(X_i\wedge X_j,E_a\wedge E_b)$, the curvature blocks are
\begin{align}
R_{HH,HH}&=R_B-\frac{3r^2}{4}\mathcal B+\frac{3r^2}{4}\bB(\mathcal B),\label{eq:blockHH}\\
R_{ia,jb}&=N_{ij}\delta_{ab}
+\frac{r^2}{4}\sum_l\Omega_{il}^b\Omega_{jl}^a-\frac12T_{ijab},\label{eq:blockMM}\\
R_{ij,ab}&=-\frac{r^2}{4}\sum_l
 (\Omega_{il}^a\Omega_{jl}^b-\Omega_{jl}^a\Omega_{il}^b)-T_{ijab},\label{eq:blockHV}\\
R_{ij,la}&=\frac r2\bigl((D_i\Omega)^a_{jl}-(D_j\Omega)^a_{il}\bigr)
+\frac r2(\vartheta_i\Omega^a_{jl}-\vartheta_j\Omega^a_{il})
-r\vartheta_l\Omega^a_{ij},\label{eq:blockHM}\\
R_{ia,bc}&=-\frac r2\sum_l\vartheta_l
 (\delta_{ab}\Omega^c_{il}-\delta_{ac}\Omega^b_{il}),\label{eq:blockMV}\\
R_{VV,VV}&=r^{-2}R_F-|\vartheta|^2\Id.\label{eq:blockVV}
\end{align}
Here $D$ combines the base Levi--Civita connection and the induced connection on vertical Killing fields.

Fix $(p,y)\in E$. Choose normal coordinates for $g_B$ at $p$ and a local trivialization with connection potential $A_i(p)=0$. In this trivialization, extend a $g_F$-orthonormal frame, geodesic at $y$, independently of the base coordinate. For $X_i=\partial_i-K_{A_i}$ and $E_a=r^{-1}e_a$, the brackets at the chosen point are
\[
[X_i,X_j]=-r\Omega_{ij}^aE_a,\qquad [X_i,E_a]=-\vartheta_iE_a.
\]
Koszul's formula gives
\begin{align*}
\nabla_{X_i}X_j&=(\nabla_i^BX_j)^H-\tfrac r2\Omega_{ij}^aE_a,
&(\nabla_{X_i}E_a)^H&=\tfrac r2\Omega_{ij}^aX_j,\\
\nabla_{E_a}X_i&=\tfrac r2\Omega_{ij}^aX_j+\vartheta_iE_a,
&\nabla_{E_a}E_b&=r^{-1}(\nabla^F_{e_a}e_b)^cE_c-\delta_{ab}\vartheta_iX_i.
\end{align*}
The vertical part of $\nabla_{X_i}E_a$ vanishes over the whole fiber above $p$. The mixed curvature component is therefore
\[
\langle R(X_i,E_a)E_b,X_j\rangle
=-(\partial_i\vartheta_j+\vartheta_i\vartheta_j)\delta_{ab}
-\frac12T_{ijab}-\frac{r^2}{4}\sum_l\Omega_{il}^b\Omega_{lj}^a.
\]
The first term is $N_{ij}\delta_{ab}$, and skew-symmetry of $\Omega$ gives \eqref{eq:blockMM}. The first Bianchi identity reads
\[
R_{ij,ab}=R_{ia,jb}-R_{ib,ja},
\]
which yields \eqref{eq:blockHV}. The remaining cross blocks follow from
\begin{align*}
\langle R(X_i,X_j)E_a,X_l\rangle
&=\frac12\bigl((D_i(r\Omega))_{jl}^a-(D_j(r\Omega))_{il}^a\bigr)
-r\vartheta_l\Omega_{ij}^a,\\
\langle R(X_i,E_a)E_c,E_b\rangle
&=\frac r2\sum_l\vartheta_l
 (\delta_{ac}\Omega_{il}^b-\delta_{ab}\Omega_{il}^c).
\end{align*}
Expanding $D(r\Omega)$ gives \eqref{eq:blockHM}, and the second identity is \eqref{eq:blockMV}. The horizontal submersion equation gives \eqref{eq:blockHH}. Finally, the fiber second fundamental form is $II(U,W)=-G(U,W)\nabla\log r$, so its Gauss equation gives \eqref{eq:blockVV}.

Extend the invariant fiber form vertically, using the unscaled identification, and set
\begin{equation}\label{eq:omegaconnection}
\omega_G=\pi^*\omega_B-\frac{3r^2}{4}\bB(\mathcal B)+\eta+r^2\omega_F^V.
\end{equation}
The last term has components $r^{-2}(\omega_F)_{abcd}$ in the frame $E_a$. Thus the vertical lower bound is $(\mu/r^2-|\vartheta|^2)\Id$. The form $\eta$ cancels the $-T/2$ in the mixed diagonal block and leaves $-3T/2$ in the $HH$--$VV$ block.

\subsection{Uniform lower bounds}
Put
\[
|\Omega|^2=\sum_{i<j,a}(\Omega_{ij}^a)^2,\quad
|D\Omega|^2=\sum_{l,i<j,a}((D_l\Omega)^a_{ij})^2,\quad
|T|^2=\sum_{i<j,a<b}T_{ijab}^2,
\]
and let $M_0,M_1,M_T$ be their respective supremum norms on the compact bundle with fixed unscaled metrics. If $(h,m,v)=(|\xi_H|,|\xi_M|,|\xi_V|)$, the diagonal and cross terms of $R_G+\omega_G$ have the following lower bounds:
\begin{center}
\begin{tabular}{@{}cl@{}}
\toprule
Block or cross term&Lower bound\\
\midrule
$HH,HH$&$(\kappa-3r^2M_0^2/4)h^2$\\
$M,M$&$(\lambda_{\min}N-r^2M_0^2/2)m^2$\\
$VV,VV$&$(\mu/r^2-|\vartheta|^2)v^2$\\
$HH,M$&$-2r(M_1+2|\vartheta|M_0)hm$\\
$HH,VV$&$-(3M_T+r^2M_0^2)hv$\\
$M,VV$&$-r\sqrt{2(k-1)}\,|\vartheta|M_0mv$\\
\bottomrule
\end{tabular}
\end{center}
The cross terms include the factor two in the quadratic form. To obtain these bounds, first note that the ordered array of the quadratic term in \eqref{eq:blockMM} has norm at most
$\sum_{i,l,a}(\Omega_{il}^a)^2=2|\Omega|^2$. If
$w_{ia}=\sum_l\vartheta_l\Omega_{il}^a$, then
\[
\sum_{i,a}|w_{ia}|^2\leq2|\vartheta|^2|\Omega|^2,\qquad
\sum_{a,b<c}(\delta_{ab}w_{ic}-\delta_{ac}w_{ib})^2=(k-1)|w_i|^2.
\]
For the derivative term in \eqref{eq:blockHM},
\[
\sum_{i<j,l,a}\bigl((D_i\Omega)^a_{jl}-(D_j\Omega)^a_{il}\bigr)^2
\leq4|D\Omega|^2.
\]
The map $w\mapsto\vartheta\wedge w$ has norm at most $|\vartheta|$. Applied columnwise, it bounds the two radius-dependent arrays in \eqref{eq:blockHM} by $r|\vartheta||\Omega|/\sqrt2$ and $r|\vartheta||\Omega|$. Finally, if $(W_l)_{ia}=\Omega^a_{il}$, the array in \eqref{eq:blockHV} is, up to transposition, $\sum_l\Lambda^2W_l$. Singular values give
\[
\|\Lambda^2W_l\|_{\HS}\leq\|W_l\|_{\HS}^2,\qquad
\sum_l\|W_l\|_{\HS}^2=2|\Omega|^2.
\]
Together with the remaining $-3T/2$, these estimates give the table.

Choose
\[
C=\max\{1,M_0^2,2M_1,4M_0,3M_T,\sqrt{2(k-1)}M_0\}.
\]
Then
\begin{align}
(R_G+\omega_G)(\xi,\xi)\geq{}&
(\kappa-Cr^2)h^2+(\lambda_{\min}N-Cr^2)m^2
+(\mu/r^2-|\vartheta|^2)v^2 \notag\\
&-Cr(1+|\vartheta|)hm-C(1+r^2)hv-Cr|\vartheta|mv.
\label{eq:roughblocks}
\end{align}
This $C$ is independent of $r,\varphi,\eps$.

First choose
\begin{equation}\label{eq:lambdachoice}
\Lambda\geq3(2C+16C^2/\kappa+2),
\end{equation}
then fix $\varphi$ and write $D_0=\sup|d\varphi|$. Choose $\eps>0$ so small that
\begin{gather}
|\eps\varphi|\leq\log2,\quad 2\eps\leq1,\quad \eps D_0\leq2,\quad
\eps D_0^2\leq2\Lambda/3,\label{eq:epschoice1}\\
\eps\leq\frac{\kappa}{8C},\quad \eps^3D_0^2\leq\mu,\quad
\eps\leq\frac{\mu\kappa}{128C^2},\quad
2C^2D_0^2\eps^3\leq\mu.\label{eq:epschoice2}
\end{gather}
Since
\[
\vartheta=\tfrac{\eps}{2}d\varphi,\qquad
N=-\tfrac{\eps}{2}\Hess\varphi-\tfrac{\eps^2}{4}d\varphi\otimes d\varphi,
\]
we have $\eps/2\leq r^2\leq2\eps\leq1$, $|\vartheta|\leq1$, and
$\lambda_{\min}N\geq\eps\Lambda/3$. The horizontal and vertical diagonal coefficients in \eqref{eq:roughblocks} are at least $3\kappa/4$ and $\mu/(4\eps)$. Young's inequality gives
\begin{align*}
Cr(1+|\vartheta|)hm&\leq\tfrac\kappa8h^2+16C^2\kappa^{-1}\eps m^2,\\
C(1+r^2)hv&\leq\tfrac\kappa8h^2+8C^2\kappa^{-1}v^2
\leq\tfrac\kappa8h^2+\tfrac{\mu}{16\eps}v^2,\\
Cr|\vartheta|mv&\leq\tfrac{\mu}{16\eps}v^2
+2C^2D_0^2\mu^{-1}\eps^4m^2
\leq\tfrac{\mu}{16\eps}v^2+\eps m^2.
\end{align*}
The mixed coefficient remaining in \eqref{eq:roughblocks} is at least
\[
\eps(\Lambda/3-2C-16C^2/\kappa-1)\geq\eps.
\]
The remaining horizontal and vertical coefficients are $\kappa/2$ and $\mu/(8\eps)$. This proves Proposition~\ref{prop:connection}.
The choices are uniform for a compact smooth family with common $\kappa,\mu$, bounded unscaled connection tensors, a common Hessian constant, and bounded $\|\varphi\|_{C^0}+\|d\varphi\|_{C^0}$: the same finite list of strict smallness conditions then has a positive common solution.

\subsection{The rescaled curvature operator}
Chen--Deng--Zhang used the rescaling below for a principal $\Sp(1)$-bundle and tested the limiting form on simple bivectors \cite[proof of Proposition~4.1, (31)--(32)]{CDZ15}. The positive modified operators on our base and fiber give a bound on the full exterior square of the associated bundle. Proposition~\ref{prop:schurcriterion} characterizes this bound for the four-form \eqref{eq:omegaconnection}.

To describe the small-fiber limit, give the horizontal and vertical bundles the fixed metrics $g_B$ and $g_F$, and set
\[
\mathcal E=\Lambda^2H\oplus(H\otimes V)\oplus\Lambda^2V.
\]
Let $\mathcal I_\eps$ be the isometry from this reference bundle to the exterior square for $G$: it multiplies the mixed and vertical summands by $r^{-1}$ and $r^{-2}$, respectively. On $\mathcal E$ put
\begin{equation}\label{eq:rescaledoperator}
\mathcal D_\eps=\operatorname{diag}(1,\eps^{-1/2},\eps^{1/2}),\qquad
\mathcal P_\eps=\mathcal D_\eps\mathcal I_\eps^*(R_G+\omega_G)\mathcal I_\eps\mathcal D_\eps.
\end{equation}
Here the curvature forms are viewed as self-adjoint operators and $\mathcal I_\eps^*$ is the adjoint of $\mathcal I_\eps$. The reference bundle and its metric are independent of $\eps$. For every $\eps>0$, the congruence \eqref{eq:rescaledoperator} is invertible and preserves positive definiteness.

In the normalized frames used above, define
\[
\mathcal J_{ij,la}=\tfrac12\bigl((D_i\Omega)^a_{jl}-(D_j\Omega)^a_{il}\bigr),\qquad
\mathcal W_{ia,jb}=\tfrac14\sum_l\Omega_{il}^b\Omega_{jl}^a.
\]
The formulas for the six blocks and \eqref{eq:omegaconnection} show that, for $t=\sqrt\eps\geq0$, the family $\mathcal P_{t^2}$ is smooth up to the boundary $t=0$. Its limiting operator is
\begin{equation}\label{eq:collapseoperator}
\mathcal P_0=
\begin{pmatrix}
R_B+\omega_B&\mathcal J&0\\
\mathcal J^*&-\tfrac12\Hess\varphi\otimes\Id+\mathcal W&0\\
0&0&R_F+\omega_F
\end{pmatrix}.
\end{equation}
Indeed $r/\sqrt\eps=e^{\eps\varphi/2}$ and
\[
N/\eps=-\tfrac12\Hess\varphi-\tfrac\eps4d\varphi\otimes d\varphi.
\]
The rescaled $HH$--$M$ block is $\mathcal J+O(\eps)$, the $HH$--$VV$ block is $-3\sqrt\eps\,T/2+O(\eps^{3/2})$, and the $M$--$VV$ block is $O(\eps^{3/2})$. The three diagonal blocks differ from their displayed limits by $O(\eps)$. These statements are tensorial; on the compact bundle the remainders are uniform. In particular, for a constant $C_\varphi<\infty$ and all sufficiently small $\eps$,
\begin{equation}\label{eq:collapseerror}
\|\mathcal P_\eps-\mathcal P_0\|_{\op}\leq C_\varphi\sqrt\eps.
\end{equation}

The preceding component estimates give $\|\mathcal J\|\leq M_1$ and $\|\mathcal W\|\leq M_0^2/2$. Hence for $\zeta=(h,m,v)\in\mathcal E$, now using the letters for vectors in the three summands,
\begin{align*}
\mathcal P_0(\zeta,\zeta)
&\geq\kappa|h|^2+(\Lambda/2-M_0^2/2)|m|^2+\mu|v|^2-2M_1|h||m|\\
&\geq\tfrac{3\kappa}{4}|h|^2+
 \bigl(\Lambda/2-M_0^2/2-4M_1^2/\kappa\bigr)|m|^2+\mu|v|^2\\
&\geq\tfrac{3\kappa}{4}|h|^2+2|m|^2+\mu|v|^2.
\end{align*}
The last line follows from \eqref{eq:lambdachoice} and $C\geq M_0^2,2M_1,1$. Choose $\eps$ so that the right side of \eqref{eq:collapseerror} is at most $\min\{\kappa/4,1,7\mu/8\}$. Undoing the congruence \eqref{eq:rescaledoperator} recovers \eqref{eq:connectionbound}; conditions \eqref{eq:epschoice1}--\eqref{eq:epschoice2} give explicit sufficient choices of $\eps$.

The $HH$--$M$ term $\mathcal J$ survives the rescaling and is controlled by the Hessian term. Before adding $\eta$, the rescaled mixed block contains $-T/(2\eps)$, a trace-free symmetric operator on $H\otimes V$ that has both signs whenever $T\neq0$. The form $\eta$ cancels this term, while its remaining contribution to the $HH$--$VV$ block tends to zero.

\subsection{A Schur complement criterion}
Keep the metrics, connection, and positive modified base and fiber operators of Proposition~\ref{prop:connection}, and let $\varphi$ be any fixed smooth function. The block expansions and convergence estimate \eqref{eq:collapseerror} still hold. On the reference bundle write
\[
\mathcal A=R_B+\omega_B,\qquad \mathcal F=R_F+\omega_F,\qquad
\mathcal S_\varphi=-\tfrac12\Hess\varphi\otimes\Id+\mathcal W
-\mathcal J^*\mathcal A^{-1}\mathcal J.
\]
The inverse exists smoothly because $\mathcal A\geq\kappa\Id$. All three terms of $\mathcal S_\varphi$ are evaluated at the same point of the associated bundle; in particular its condition includes every point of the fiber.

\begin{proposition}\label{prop:schurcriterion}
For the four-form \eqref{eq:omegaconnection}, the condition $\mathcal S_\varphi>0$ is equivalent to the existence of constants $d_*,\eps_*>0$ such that, for every $0<\eps<\eps_*$,
\begin{equation}\label{eq:weightedcoercivity}
(R_G+\omega_G)(\xi,\xi)\geq d_*\bigl(|\xi_H|_G^2+\eps|\xi_M|_G^2+\eps^{-1}|\xi_V|_G^2\bigr)
\quad\text{for every }\xi\in\Lambda^2TE.
\end{equation}
If $\mathcal S_\varphi$ has a negative direction at a point, then $R_G+\omega_G$ has a negative direction there for all sufficiently small $\eps>0$.
\end{proposition}
\begin{proof}
For $\zeta=(h,m,v)$, completing the square in \eqref{eq:collapseoperator} gives the identity
\begin{equation}\label{eq:schursquare}
\mathcal P_0(\zeta,\zeta)=
\bigl\langle\mathcal A(h+\mathcal A^{-1}\mathcal Jm),h+\mathcal A^{-1}\mathcal Jm\bigr\rangle
+\langle\mathcal S_\varphi m,m\rangle+\langle\mathcal Fv,v\rangle.
\end{equation}
Thus $\mathcal P_0>0$ if and only if $\mathcal S_\varphi>0$. If the latter holds, compactness gives $\mathcal S_\varphi\geq s_*\Id$ with $s_*>0$. Put $j_*=\sup\|\mathcal J\|$ and
\[
d_0=\min\left\{\mu,\frac{\min\{\kappa,s_*\}}{(1+j_*/\kappa)^2}\right\}>0.
\]
The inverse of the triangular map $(h,m)\mapsto(h+\mathcal A^{-1}\mathcal Jm,m)$ has norm at most $1+j_*/\kappa$. Equation~\eqref{eq:schursquare} therefore gives $\mathcal P_0\geq d_0\Id$. Choose $\eps_*$ so that the error in \eqref{eq:collapseerror} is at most $d_0/2$. Then $\mathcal P_\eps\geq(d_0/2)\Id$. Undoing \eqref{eq:rescaledoperator} gives \eqref{eq:weightedcoercivity} with $d_*=d_0/2$.

Conversely, \eqref{eq:weightedcoercivity} becomes $\mathcal P_\eps\geq d_*\Id$ under the same congruence. Its limit satisfies $\mathcal P_0\geq d_*\Id$. Substitution of $(h,m,v)=(-\mathcal A^{-1}\mathcal Jm,m,0)$ in \eqref{eq:schursquare} proves $\mathcal S_\varphi>0$. If instead $\langle\mathcal S_\varphi m,m\rangle<0$ for some $m$, that same fixed reference bivector gives a strictly negative value of $\mathcal P_0$. Continuity and the invertible congruence give the final assertion.
\end{proof}

If $\mathcal S_\varphi$ is positive semidefinite with a nontrivial kernel, the uniform lower bound \eqref{eq:weightedcoercivity} fails. Strict positivity of $R_G+\omega_G$, with $\omega_G$ given by \eqref{eq:omegaconnection}, for an individual $\eps>0$ then depends on the higher-order terms in $\mathcal P_\eps$.

For the round southern cap used below, $\mathcal A=\Id$ and $\varphi=-A_0\cos t$. With $c_0=|\cos t_0|$, define
\[
Q_*=\max\left\{0,\sup_E\lambda_{\max}(\mathcal J^*\mathcal J-\mathcal W)\right\}.
\]
The inequality $A_0c_0/2\geq Q_*+1$ gives $\mathcal S_\varphi\geq\Id$ throughout the cap, a sufficient concavity condition involving only $\Omega$ and $D\Omega$. The tensor $T$ enters the error estimate and the subsequent choice of $\eps$. We use the explicit constants in \eqref{eq:connectionbound} in the proof of Theorem~\ref{thm:A}.

\begin{corollary}\label{cor:spherebundle}
For the unit sphere bundle of a Euclidean vector bundle of rank at least three with a fixed metric connection, Proposition~\ref{prop:connection} applies with $\mu=1$ and $\omega_F=0$.
\end{corollary}
\begin{proof}
The unit round fiber has curvature operator $\Id$.
\end{proof}
Suppose a compact group acts by bundle automorphisms preserving the connection, the base and fiber metrics, and $\varphi$. It then preserves $G$ and the splitting $H\oplus V$. Averaging $\omega_G$ under this action preserves \eqref{eq:connectionbound}. For a free action, the averaged form and \eqref{eq:quotientfourform} give strongly positive curvature on the quotient.

\section{The northern disk metric}
\label{sec:filling}

Following the northern-disk construction in \cite{HLY7}, we use a doubly warped metric and estimate its curvature operator on the exterior square of the horizontal space.

For $x\in S(V)$ let $K_x:\operatorname{Im}\HH\to T_xS(V)$ be the infinitesimal action of $\rho$, and fix
$L\geq\max\{1,\sup_x\|K_x\|_{\op}\}$. On $D(V)\times S^3$ consider
\begin{equation}\label{eq:northmetric}
G_N=ds^2+F(s)^2h_{S(V)}+r(s)^2h_{S^3},\qquad
q\star(s,x,u)=(s,\rho(q)x,qu).
\end{equation}
The sphere metrics have unit curvature. Right translations in the $S^3$ factor are isometries and commute with the auxiliary action, so it suffices to work at $u=1$. In normalized angular and vertical components its infinitesimal orbit is $(FK_xv,rv)$. Its orthogonal complement is
\begin{equation}\label{eq:graph}
\lambda\partial_s+X+TX,\qquad
T=-Fr^{-1}K_x^*,\qquad \|T\|\leq LF/r.
\end{equation}

\begin{lemma}\label{lem:graph}
For a linear map $T:H\to E$, define
$J_T(X\wedge Y)=X\otimes TY-Y\otimes TX$. Then
\[
\|J_T\zeta\|^2\leq2\|T\|^2\|\zeta\|^2
\quad(\zeta\in\Lambda^2H).
\]
\end{lemma}
\begin{proof}
If $A$ is the skew coefficient matrix of $\zeta$, then
$\|A\|_{\HS}^2=2\|\zeta\|^2$, and $J_T\zeta$ has coefficient matrix $AT^t$. Thus
\[
\|J_T\zeta\|^2=\tr(A^tAT^tT)
\leq\|T\|^2\tr(A^tA)=2\|T\|^2\|\zeta\|^2.
\]
The inequality follows by pairing the positive semidefinite matrices $A^tA$ and $\|T\|^2\Id-T^tT$.
\end{proof}

The doubly warped connection gives a diagonal curvature operator on the radial--angular, radial--vertical, angular, vertical, and mixed-factor blocks, with coefficients
\[
-F''/F,\quad-r''/r,\quad(1-F'^2)/F^2,\quad(1-r'^2)/r^2,\quad-F'r'/(Fr).
\]
The cross blocks vanish. If $\mathcal L$ is the graph injection in \eqref{eq:graph}, an arbitrary bivector $\partial_s\wedge Z+\zeta$ maps to components
\[
\partial_s\wedge Z,\quad \partial_s\wedge TZ,\quad
\zeta,\quad J_T\zeta,\quad(\Lambda^2T)\zeta.
\]
When $F',r'\geq0$ and $r'<1$, Lemma~\ref{lem:graph} therefore gives
\begin{equation}\label{eq:northquadratic}
R_{G_N}\bigl((\Lambda^2\mathcal L)(\partial_s\wedge Z+\zeta)\bigr)
\geq P_R|Z|^2+P_H|\zeta|^2,
\end{equation}
where a single argument means evaluation on the square and
\begin{equation}\label{eq:PRPH}
P_R=-F''/F-L^2F^2(r'')_+/r^3,\qquad
P_H=(1-F'^2)/F^2-2L^2FF'r'/r^3.
\end{equation}
Positivity of these two functions controls all horizontal bivectors.

\subsection{The profile and its parameters}
Fix $F_a,A_0>0$. Choose a smooth nondecreasing $\eta$ with
$0\leq\eta\leq1$, $\eta=0$ on $(-\infty,1/4]$, and $\eta=1$ on $[1/2,\infty)$, and put $C_\eta=\sup|\eta'|$. Choose $\delta>0$ with
\begin{equation}\label{eq:deltachoice}
\delta\leq F_a/2,\qquad
\delta\leq\frac1{32L^2A_0F_a^3},\qquad
\delta^3\leq\frac1{32L^2A_0F_a(1+C_\eta)}.
\end{equation}
Define
\begin{equation}\label{eq:Fprofile}
F'=\frac{\delta}{\sqrt{\delta^2+F^2}},\quad F(0)=0,\qquad
\ell=\int_0^{F_a}\sqrt{1+z^2/\delta^2}\,dz.
\end{equation}
The inverse of the strictly increasing integral is smooth and satisfies $F(\ell)=F_a$. Direct differentiation gives
\begin{equation}\label{eq:Fcurvature}
-F''/F=\frac{\delta^2}{(\delta^2+F^2)^2},\qquad
(1-F'^2)/F^2=\frac1{\delta^2+F^2}.
\end{equation}
These expressions extend positively to $F=0$. Also
\[
\ell=\frac{F_a\sqrt{\delta^2+F_a^2}+\delta^2\arsinh(F_a/\delta)}{2\delta}
\leq F_a+\frac{F_a^2}{2\delta},
\]
where the bound follows by integrating $\sqrt{1+x^2}\leq1+x$ for $x\geq0$.

Suppose the boundary data satisfy
\begin{equation}\label{eq:boundaryparameters}
r_a,q_s>0,\qquad q_s/r_a^2\leq A_0F_a/2,\qquad
q_s\ell\leq1/2,\qquad d:=r_aq_s<1,
\end{equation}
and set
\begin{equation}\label{eq:rprofile}
r(s)=r_a-d\int_s^\ell\eta(v/\delta)\,dv.
\end{equation}
Then
\[
r_a/2\leq r\leq r_a,\qquad
r'=d\eta\geq0,\qquad r''=d\delta^{-1}\eta'\geq0,\qquad
d/r^3\leq8q_s/r_a^2\leq4A_0F_a.
\]
Since $\ell\geq F_a\geq2\delta$, the boundary logarithmic derivative is $r'(\ell)/r_a=q_s$.

\begin{proposition}\label{prop:filling}
The metric \eqref{eq:northmetric} defined by \eqref{eq:Fprofile} and \eqref{eq:rprofile} extends smoothly over the center. Its quotient is a strongly positively curved disk. A smooth modifying four-form gives the lower bound
\begin{equation}\label{eq:northbound}
c_N=\left(1+\frac{4L^2F_a^2}{r_a^2}\right)^{-2}
\frac{\delta^2}{(\delta^2+F_a^2)^2}>0.
\end{equation}
The boundary metric on the total space is $F_a^2h_{S(V)}+r_a^2h_{S^3}$, and, in normalized components,
\[
B_N(X+U,X+U)=\mu_N|X|^2+q_s|U|^2,\qquad
\mu_N=\frac{\delta}{F_a\sqrt{\delta^2+F_a^2}}>0.
\]
\end{proposition}
\begin{proof}
On the support of $r''$ we have $s\leq\delta/2$ and $F\leq s$, so
\[
-F''/F\geq\frac{16}{25\delta^2},\qquad
\frac{L^2F^2r''}{r^3}\leq L^2A_0F_aC_\eta\delta
\leq\frac1{32\delta^2}.
\]
Thus $P_R\geq487/(800\delta^2)$ there. Elsewhere $r''=0$. Because $F_a\geq2\delta$, both regions satisfy
$P_R\geq p_*:=\delta^2/(\delta^2+F_a^2)^2$.

The ratio of the negative term in $P_H$ to its positive term is at most
\[
\frac{2L^2FF'r'}{r^3}(\delta^2+F^2)
\leq8L^2A_0F_a\delta F\sqrt{\delta^2+F^2}
\leq4\sqrt5L^2A_0F_a^3\delta\leq\frac{\sqrt5}{8}<\frac12.
\]
Consequently $P_H\geq1/(2(\delta^2+F_a^2))\geq p_*$. Also $r'\leq d<1$.
The squared norm of $\mathcal L$ is at most
$H_*=1+4L^2F_a^2/r_a^2$, so $\|\Lambda^2\mathcal L\|^2\leq H_*^2$.
Equation~\eqref{eq:northquadratic} gives $p_*H_*^{-2}$ on the horizontal exterior square, measured in the total-space metric. Equation~\eqref{eq:quotientfourform}, with modifying form $3\bB(A^*A)$, proves \eqref{eq:northbound}.

The defining integral for $F$ is a smooth odd function near zero with derivative one. Its inverse is therefore smooth and odd, with $F'(0)=1$ and
$F(s)=s-s^3/(6\delta^2)+O(s^5)$. Thus $F(s)/s$ is smooth and even near zero. Since $r$ is constant for $s\leq\delta/4$, the metric on the total space is smooth at the center. There the auxiliary orbit is the whole fiber and the horizontal space is tangent to the base disk; the curvature operator restricted to its exterior square equals $\delta^{-2}\Id$.

Let $\mathcal K$ denote the full infinitesimal auxiliary action on the product disk. The horizontal projection is
\[
\mathsf H=\Id-\mathcal K(\mathcal K^*\mathcal K)^{-1}\mathcal K^*.
\]
The fiber component makes $\mathcal K$ injective at every point, including the center; its Gram matrix is at least $r^2\Id$. In Cartesian disk coordinates all entries and the inverse are smooth. Thus $A$ and the basic four-form \eqref{eq:basicfourform} are smooth through the center and across all changes of base-orbit rank. The lower bound extends by continuity. Differentiation in the outward direction $\partial_s$ gives the boundary formulas.
\end{proof}

\section{Gluing modified curvature operators}
\label{sec:gluing}

We prove Theorem~\ref{thm:B}. The empty-boundary case is immediate. Otherwise it suffices to modify the tensors in a compact collar of the common boundary $X$, contained in the prescribed neighborhood. All estimates below are taken on this collar. For a metric $g$, write
\[
(\Lambda^2g)(u\wedge v,w\wedge x)=g(u,w)g(v,x)-g(u,x)g(v,w).
\]
The assumption is positivity of the bilinear forms
$P_\pm=R_{g_\pm}+\omega_\pm-c\Lambda^2g_\pm$.

\subsection{Interpolation for a positive derivative jump}
First suppose $B_-+\phi^*B_+>0$. Use a signed normal coordinate, increasing from the minus to the plus side, and write
\[
g_-=dz^2+h_-(z)\quad(z\leq0),\qquad
g_+=dz^2+h_+(z)\quad(z\geq0),\qquad h_-(0)=h_+(0)=h.
\]
Unless indicated otherwise, tensor norms on the collar are taken with respect to the fixed product metric $dz^2+h$.
Then
\begin{equation}\label{eq:jump}
P_0=h_-'(0),\qquad Q_0=h_+'(0),\qquad
\Delta=P_0-Q_0=2(B_-+\phi^*B_+)\geq2b_*h,\quad b_*>0.
\end{equation}
For a small $\tau>0$, put
\[
a_\tau=h_-(-\tau),\ b_\tau=h_+(\tau),\
P_\tau=h_-'(-\tau),\ Q_\tau=h_+'(\tau),\
D_\tau=(b_\tau-a_\tau)/(2\tau).
\]
On $[-\tau,\tau]$, take the cubic Hermite interpolation
\begin{align}
H_z={}&\frac{z+\tau}{2\tau}b_\tau-\frac{z-\tau}{2\tau}a_\tau \notag\\
&+\frac{(z-\tau)^2(z+\tau)}{4\tau^2}(P_\tau-D_\tau)
+\frac{(z+\tau)^2(z-\tau)}{4\tau^2}(Q_\tau-D_\tau).
\label{eq:Hermite}
\end{align}
It matches the values and first derivatives at both endpoints. For
$\lambda=(z+\tau)/(2\tau)$, Taylor expansion in a fixed finite boundary atlas gives
\begin{equation}\label{eq:Hermiteest}
\begin{aligned}
H_z&=h+O(\tau)&&\text{in }C_X^2,\\
H_z'&=(1-\lambda)P_0+\lambda Q_0+O(\tau)&&\text{in }C_X^1,\\
H_z''&=-\Delta/(2\tau)+O(1)&&\text{in }C_X^0.
\end{aligned}
\end{equation}
For the last assertion, differentiation of \eqref{eq:Hermite} gives exactly
\[
H_z''=\frac{3z}{2\tau^2}(P_\tau+Q_\tau-2D_\tau)
+\frac{Q_\tau-P_\tau}{2\tau}.
\]
The parenthesis in the first term is $O(\tau)$ and $|z|\leq\tau$. Tangential derivatives commute with the scalar coefficients. For small $\tau$, $G_\tau=dz^2+H_z$, continued by the given metrics, is positive definite, $C^1$, and piecewise smooth.

\subsection{The curvature blocks on the strip}
For a symmetric form $S$ on $TX$ let $\Lambda^2S$ denote its induced quadratic exterior-power form. Direct expansion yields
\begin{equation}\label{eq:wedgeidentity}
\Lambda^2((1-\lambda)P+\lambda Q)
=(1-\lambda)\Lambda^2P+\lambda\Lambda^2Q
-\lambda(1-\lambda)\Lambda^2(P-Q).
\end{equation}
In particular $\Lambda^2\Delta>0$ under \eqref{eq:jump}.
Let $\omega_\pm^T$ denote the tangential restrictions at $z=0$ and set
$\omega_\tau^T=(1-\lambda)\omega_-^T+\lambda\omega_+^T$, with no normal component on the strip. For
$\mathcal P_\tau=R_{G_\tau}+\omega_\tau^T-c\Lambda^2G_\tau$, the Gauss equation gives
\begin{align}
\mathcal P_\tau|_{\Lambda^2TX}
={}&(1-\lambda)P_-|_{\Lambda^2TX}+\lambda P_+|_{\Lambda^2TX}\notag\\
&+\frac{\lambda(1-\lambda)}4\Lambda^2\Delta+O(\tau).
\label{eq:tangentstrip}
\end{align}
Indeed $R_{G_\tau}|_{\Lambda^2TX}=R_{H_z}-\frac14\Lambda^2H_z'$,
$R_{H_z}=R_h+O(\tau)$, and $c\Lambda^2H_z=c\Lambda^2h+O(\tau)$.
The first two forms in \eqref{eq:tangentstrip} are positive definite on the compact boundary. Hence the tangential block is at least $a\Id$ for some $a>0$ independent of small $\tau$.

The radial and cross blocks of a normal collar are
\begin{align*}
R_{G_\tau}(\partial_z\wedge X_i,\partial_z\wedge X_j)
&=-\tfrac12H_{ij}''+\tfrac14H_{ik}'H^{kl}H_{lj}',\\
R_{G_\tau}(X_i\wedge X_j,X_k\wedge\partial_z)
&=\tfrac12\bigl((D_i^HH')_{jk}-(D_j^HH')_{ik}\bigr).
\end{align*}
Thus the radial block of $\mathcal P_\tau$ is at least
$(b_0/\tau-C_0)\Id$, with $b_0>0$, and the cross block has norm at most $M$, with constants independent of small $\tau$. The cross block contains no $H''$. For $\xi=\alpha+\partial_z\wedge Z$,
\begin{align*}
\mathcal P_\tau(\xi,\xi)
&\geq a|\alpha|^2+(b_0/\tau-C_0)|Z|^2-2M|\alpha||Z|\\
&\geq\tfrac a2|\alpha|^2+(b_0/\tau-C_0-2M^2/a)|Z|^2.
\end{align*}
After decreasing $\tau$, this is at least $\frac a2(|\alpha|^2+|Z|^2)$. In dimension two the tangential exterior square is zero and only the radial estimate is needed.

Fix such a $\tau$. On the original pieces retain $\omega_\pm$, and on the interpolation strip use $\omega_\tau^T$. This gives a bounded piecewise smooth four-form, possibly discontinuous at the interfaces. On a compact collar there is $c_*>0$ such that on every smooth piece and its one-sided limits
\begin{equation}\label{eq:piecewisepos}
R_{G_\tau}+\omega-c\Lambda^2G_\tau\geq c_*\Lambda^2G_\tau.
\end{equation}
Outside this collar, the original tensors remain unchanged.

\subsection{Smoothing both tensors}
Fix the Hermite width $\tau$. Consider one interface, shifted to $z=0$, and write the resulting metric as $G=dz^2+k_z$. The smoothing width chosen below may depend on $\tau$. The first jets of $G$ agree at the interface, so its weak second derivatives are bounded and have no singular mass. Choose $\ell_0>0$ so that $|z|<3\ell_0$ contains no other interface. Let $\chi_\nu$ be a nonnegative smooth convolution kernel of integral one, supported in $(-\nu,\nu)$, where $\nu<\ell_0/2$. Using the product identification $TX\oplus\R\partial_z$, define
\[
k_z^\nu=\int\chi_\nu(z-s)k_s\,ds,\qquad
G^\nu=dz^2+k_z^\nu,\qquad
\omega^\nu=\int\chi_\nu(z-s)\omega_s\,ds.
\]
The same scalar kernel is used for every component. Boundary coordinate changes are independent of $z$, so these expressions define tensors. The metric stays positive definite and converges in $C^1$. Normal derivatives fall on the kernel; tangential derivatives commute with integration and are bounded on the finitely many smooth pieces. Thus both regularized tensors are smooth.

In local coordinates the lowered bivector components are
\begin{align*}
R_{ij,kl}(G)={}&\tfrac12\bigl(\partial_i\partial_lG_{jk}+\partial_j\partial_kG_{il}
-\partial_i\partial_kG_{jl}-\partial_j\partial_lG_{ik}\bigr)\\
&+G_{ab}\bigl(\Gamma_{il}^a\Gamma_{jk}^b-\Gamma_{ik}^a\Gamma_{jl}^b\bigr).
\end{align*}
Thus $R(G)=\mathcal L(D^2G)+\mathcal Q(G,DG)$, where $\mathcal L$ has constant coefficients and $\mathcal Q$ is smooth on positive definite metrics and their first jets. Weak differentiation commutes with convolution, and therefore
\[
R(G^\nu)=\chi_\nu*R(G)+E_\nu,\qquad
E_\nu=\mathcal Q(G^\nu,DG^\nu)-\chi_\nu*\mathcal Q(G,DG),
\qquad \|E_\nu\|_{C^0}\to0.
\]
The last conclusion uses $C^1$ convergence and uniform continuity on the compact collar. Consequently
\begin{equation}\label{eq:mollification}
R_{G^\nu}+\omega^\nu-c\Lambda^2G^\nu
=\chi_\nu*(R_G+\omega-c\Lambda^2G)+E_\nu^c,\qquad
\|E_\nu^c\|_{C^0}\to0.
\end{equation}

Choose a fixed product metric $\overline G$ and $0<m_*\leq M_*$ with
$m_*\overline G\leq G\leq M_*\overline G$. The same bounds hold for $G^\nu$.
For a bivector transported by the product structure, \eqref{eq:piecewisepos} gives a lower bound $c_*m_*^2|\xi|_{\overline G}^2$ almost everywhere in the convolution variable. Averaging in \eqref{eq:mollification} shows
\[
(R_{G^\nu}+\omega^\nu-c\Lambda^2G^\nu)(\xi,\xi)
\geq\frac{c_*m_*^2}{2M_*^2}|\xi|_{G^\nu}^2
\]
for small $\nu$. A fixed cutoff, equal to one for $|z|\leq\ell_0$ and zero for $|z|\geq2\ell_0$, joins the regularized tensors to the original ones. Where the cutoff varies, convolution sees only a single smooth side; there the metric converges in $C^2$ and the four-form in $C^0$. Positivity persists. Applying this construction in disjoint strips around both interfaces proves the strict-jump case.

\subsection{Semidefinite jumps and variants}
If $B_-+\phi^*B_+\geq0$, use an inward collar $g_-=d\rho^2+h_\rho$. Choose a fixed smooth function $f$ supported in that collar and equal to $\rho$ near zero. For small $s>0$, replace
\[
h_\rho\quad\text{by}\quad h_\rho-2sf(\rho)h_0.
\]
This is a small $C^2$ perturbation supported in the prescribed neighborhood. Since the lower bound is strict on the compact collar, it persists with the original four-form. The boundary metric is unchanged, while the outward form increases by $sh_0$, because $B_-=-h_0'/2$. The jump is now positive definite. The preceding construction completes the proof of Theorem~\ref{thm:B}.

\begin{corollary}\label{cor:almost}
Under the boundary hypotheses of Theorem~\ref{thm:B}, if
$R_{g_\pm}+\omega_\pm\geq0$, then for every $\eps>0$ the glued manifold has a smooth metric and four-form with $R_g+\omega>-\eps\Id$, equal to the original tensors outside any prescribed neighborhood of the gluing hypersurface.
\end{corollary}
\begin{proof}
Apply Theorem~\ref{thm:B} with $c=-\eps$.
\end{proof}

\begin{corollary}\label{cor:familygluing}
Let $\pi_\pm:\mathcal M_\pm\to Z$ be smooth bundles of manifolds with boundary over a compact smooth parameter manifold $Z$, possibly with boundary, and assume that their fiber-boundary bundles $\partial_v\mathcal M_\pm$ are compact. Suppose smooth vertical tensors $g_\pm,\omega_\pm$ and a smooth bundle isomorphism $\Phi:\partial_v\mathcal M_-\to\partial_v\mathcal M_+$ satisfy the hypotheses of Theorem~\ref{thm:B} on each fiber with a common threshold $c$. Then the glued bundle admits smooth vertical tensors satisfying its conclusion on every fiber. They may be chosen equal to the given tensors outside any prescribed open neighborhood of the gluing hypersurface bundle. If a compact group preserves the given tensors and $\Phi$, they may be chosen invariant.
\end{corollary}
\begin{proof}
The fiberwise normal exponential maps give collars of the compact fiber-boundary bundles with a common positive width. Strict positivity on a compact collar gives a uniform margin, and smoothness gives uniform bounds for the derivatives used in the proof of Theorem~\ref{thm:B}. Choose its boundary perturbation, Hermite width, and convolution width successively and uniformly. The collar normal coordinate is global on each boundary bundle, and changes of boundary charts are independent of that coordinate. The construction therefore defines smooth vertical tensors globally; parameter derivatives commute with convolution. For an invariant family, the normal collars are equivariant and all modifications use invariant tensors and scalar normal functions.
\end{proof}

\section{Quaternionic transitions and the two quotient disks}
\label{sec:quotient}

We prove Theorem~\ref{thm:A}. Equivariance gives $a(\sigma_ax)=a(x)$, so $\sigma_{a^{-1}}$ is the inverse of $\sigma_a$. To check orientation, put $\gamma=a^{-1}$ and $\theta=\gamma^{-1}d\gamma$. Differentiation gives
\[
d\sigma_a=\rho(\gamma)(\Id+K_x\theta),\qquad
\theta K_x=\Ad_{\gamma^{-1}}-\Id.
\]
The determinant identity for rectangular products yields
$\det(\Id+K_x\theta)=\det(\Id+\theta K_x)=\det\Ad_{\gamma^{-1}}=1$.
The factor $\rho(\gamma)$ preserves tangent orientation. Similarly $L_{b^{-1}}$ is the inverse of $L_b$, and invariance gives $(b^{-1}db)K_x=0$, so $L_b$ also preserves orientation.

\subsection{The quotient and its attaching map}
Define $\tau_x\in\SO(4)$ by $\tau_x(v)=a(x)vb(x)^{-1}$. Equation~\eqref{eq:equivariance} gives
\begin{equation}\label{eq:tauequivariance}
\tau_{\rho(q)x}=L_q\tau_xL_q^{-1}.
\end{equation}
Glue trivial rank-four Euclidean bundles over the two disks of $S(\R\oplus V)$ by
$v_S=\tau_x(v_N)$, and take the unit sphere bundle. Equation~\eqref{eq:tauequivariance} makes
$q\star(x,v_i)=(\rho(q)x,qv_i)$ a well-defined free action.

Each orbit over a disk has the unique representative $(\rho(v_i^{-1})x,1)$, including at the center. These are smooth disk coordinates. If $y=\rho(v_N^{-1})x$, then
\[
\rho(v_S^{-1})x=\rho\bigl(b(y)a(y)^{-1}\bigr)y=L_b\sigma_a(y).
\]
Thus the quotient has the attaching map asserted in Theorem~\ref{thm:A}.

\subsection{The southern connection and the northern filling}
Use polar coordinates $(\cos t,\sin t\,x)$ on the base sphere. Fix
$\pi/2<t_0<t_1<\pi$, let $F_0=\sin t_0$, and choose a cutoff $\chi$ equal to zero near $t_0$ and one for $t\geq t_1$. In the northern boundary frame and the frame extending over the southern cap, take
\[
A_N=\chi\tau^{-1}d\tau,\qquad
A_S=(\chi-1)d\tau\,\tau^{-1}.
\]
They satisfy $A_N=\tau^{-1}A_S\tau+\tau^{-1}d\tau$; since $A_S=0$ near the south pole, the connection extends smoothly. Equation~\eqref{eq:tauequivariance} makes it invariant under the auxiliary action.

Apply Corollary~\ref{cor:spherebundle} over the round cap $t_0\leq t\leq\pi$, with $\kappa=\mu=1$. Choose $A_0$ so that $A_0|\cos t_0|\geq\Lambda$ and set
\[
\varphi=-A_0\cos t,\qquad r_S^2=\eps e^{-\eps A_0\cos t}.
\]
Then $-\Hess\varphi=-A_0\cos t\,g_B\geq\Lambda g_B$. The resulting connection metric is strongly positively curved. Averaging its modifying form under the auxiliary action and applying \eqref{eq:quotientfourform} gives a smooth strongly positive quotient disk.

For the northern filling, first fix $L\geq\max\{1,\sup_x\|K_x\|\}$ and choose $\delta,F,\ell$ by \eqref{eq:deltachoice}--\eqref{eq:Fprofile} with $F_a=F_0$. These choices precede the choice of $\eps$. At the southern boundary put
\[
r_0^2=\eps e^{\eps A_0|\cos t_0|},\qquad q_s=\eps A_0F_0/2.
\]
Then $q_s/r_0^2\leq A_0F_0/2$. Decreasing $\eps$ makes $q_s\ell\leq1/2$ and $r_0q_s<1$, so Proposition~\ref{prop:filling} applies. In the common northern frame the southern connection is a product near the boundary. The common boundary metric is
$F_0^2h_{S(V)}+r_0^2h_{S^3}$, with fiber logarithmic derivative $q_s$.

\subsection{Boundary metrics and second fundamental forms}
Set $f=L_b\sigma_a$, $\mu_N=F'(\ell)/F_0>0$, $\mu_S=\cot t_0<0$, and $C_x=\Id+(F_0^2/r_0^2)K_xK_x^*$.
\begin{proposition}[Boundary compatibility]\label{prop:boundary}
The quotient boundary metrics satisfy $h_N=f^*h_S$, and
\[
h_N^{-1}(B_N+f^*B_S)=(\mu_N-\mu_S)C_x^{-1}
\geq\frac{\mu_N-\mu_S}{1+L^2F_0^2/r_0^2}\Id>0.
\]
These tensors are smooth even where the rank of $K_x$ changes.
\end{proposition}
\begin{proof}
The boundary metrics on the total spaces and the auxiliary actions agree in the northern frame, hence $h_N=f^*h_S$.

For a quotient-boundary vector $Y$, let $X+U$ be its common horizontal lift in normalized components for the total-space metric. The radial normals are horizontal. Thus
\[
B_N(Y,Y)=\mu_N|X|^2+q_s|U|^2,\qquad
f^*B_S(Y,Y)=-\mu_S|X|^2-q_s|U|^2.
\]
Their sum is $(\mu_N-\mu_S)|X|^2$. Differentiating the quotient marking $(x,v)\mapsto\rho(v^{-1})x$ at $v=1$ gives
\[
U=-\frac{F_0}{r_0}K_x^*X,\qquad
Y=\frac X{F_0}-\frac{K_xU}{r_0}=F_0^{-1}C_xX.
\]
With $Y$ measured in the unit-round angular marking, it follows that
\[
h_N(Y,Z)=F_0^2\pair{C_x^{-1}Y}{Z},\qquad
(B_N+f^*B_S)(Y,Z)=(\mu_N-\mu_S)F_0^2\pair{C_x^{-2}Y}{Z}.
\]
Consequently
\begin{equation}\label{eq:boundarysum}
h_N^{-1}(B_N+f^*B_S)
=(\mu_N-\mu_S)C_x^{-1}
\geq\frac{\mu_N-\mu_S}{1+L^2F_0^2/r_0^2}\Id>0.
\end{equation}
The orbit Gram matrix $F_0^2K_x^*K_x+r_0^2\Id$ is positive definite even where the rank of $K_x$ changes. All quotient tensors are therefore smooth there.

The same identity follows by differentiating the quotient metric. In a product region put
\[
C(s)=\Id+\frac{F(s)^2}{r(s)^2}K_xK_x^*,\qquad
h(s)=F(s)^2C(s)^{-1},\qquad
\mu=F'/F,\quad q=r'/r.
\]
Since $C'=2(\mu-q)(C-\Id)$, differentiation of the inverse gives
\begin{equation}\label{eq:quotientshape}
\frac12h'=F^2\bigl(qC^{-1}+(\mu-q)C^{-2}\bigr).
\end{equation}
Adding the north derivative and the negative of the south derivative cancels the common $q_s$ term and recovers \eqref{eq:boundarysum}. Only the inverse of the everywhere positive $C$ occurs, so this calculation also applies at changes of orbit rank.
\end{proof}
All parameters can now be fixed in the order already used: the representation and transitions determine the connection; then choose $A_0$, the northern profile parameter $\delta$, and finally $\eps$. At this fixed $\eps$, \eqref{eq:connectionbound} and the quotient formula give the southern lower bound
\[
c_S=\min\{1/2,\eps,1/(8\eps)\}>0,
\]
while \eqref{eq:northbound} gives $c_N>0$. Apply Theorem~\ref{thm:B} with $c=\tfrac12\min\{c_S,c_N\}$ and then choose its collar widths. This proves the curvature assertion in Theorem~\ref{thm:A}.

Finally, $b(\sigma_ax)=b(x)$ and $a(L_bx)=b(x)a(x)b(x)^{-1}$ show that
$L_b\sigma_a=\sigma_aL_b$. For maps of the same type,
$\sigma_a\sigma_c=\sigma_{ac}$ and $L_bL_d=L_{bd}$. Composition of attaching maps represents addition in $\Theta_n$, proving the final assertion of Theorem~\ref{thm:A}.

\subsection{Smooth families of attaching maps}
The construction extends to smooth families of compatible transitions.

\begin{corollary}\label{cor:transitionfamilies}
Fix $\rho:S^3\to\SO(V)$ as in Theorem~\ref{thm:A}. Let $Z$ be a compact smooth parameter manifold, possibly with boundary, and let $a,b:Z\times S(V)\to S^3$ be smooth maps satisfying \eqref{eq:equivariance} for each parameter. Put $f_z=L_{b_z}\sigma_{a_z}$ and form the smooth sphere bundle
\[
\mathcal X=(Z\times D(V))\cup_{(z,x)\mapsto(z,f_z(x))}(Z\times(-D(V)))\longrightarrow Z.
\]
There are a smooth metric $g$ on its vertical tangent bundle, a smooth vertical four-form $\omega$, and $c>0$ such that every fiber satisfies $R_{g_z}+\omega_z\geq c\Id$.
\end{corollary}
\begin{proof}
The explicit inverses of the transitions depend smoothly on $z$, so the gluing defines a smooth bundle. Glue the rank-four bundles by $\tau_z(v)=a_zvb_z^{-1}$ over $Z\times S(\R\oplus V)$. The auxiliary action is free on the full unit sphere bundle, and its quotient is $\mathcal X$ by the parameter-dependent disk coordinates already proved above.

Fix $t_0,t_1$ and the connection cutoff for all parameters. The connection potentials, curvature, and fiber derivatives are smooth on this compact family; the constants $M_0,M_1,M_T$ have finite common bounds. Choose successively a common $\Lambda$, $A_0$, and northern profile $\delta,F,\ell$, and then a common $\eps>0$ satisfying all the sufficient smallness conditions. The representation is fixed, so the same $L$ controls all northern graphs. The southern and northern lower bounds and the positive boundary-shape bound are then uniform and positive. All formulas for the metrics and their basic modifying forms are smooth in $z$.

Finally apply the construction of Corollary~\ref{cor:familygluing} fiberwise, with common collar and smoothing widths. The input collars here are the product radial collars in the disk charts, and the boundary identification is the smooth family $f_z$. Every operation preserves the parameter. It therefore produces the asserted smooth vertical tensors with a common positive lower bound.
\end{proof}

Over an interval, the tensors can be pulled back to one fixed sphere. Indeed, $f_zf_0^{-1}$ is an isotopy of the second disk's boundary. Its time-dependent tangent vector field extends constantly in a boundary collar and then by a cutoff to the disk interior. The flow $H_z$ extends that isotopy and is a product in a smaller collar. The identity on the first disk and $H_z$ on the second define diffeomorphisms $\Sigma_{f_0}\to\Sigma_{f_z}$. Pullback gives a smooth path of strongly positively curved metrics and modifying forms on $\Sigma_{f_0}$. For a general parameter space, the tensors are defined on the vertical tangent bundle of $\mathcal X\to Z$.

\begin{proposition}\label{prop:lift}
If $n\geq3$ and a smooth $\tau:S(V)\to\SO(4)$ satisfies
$\tau_{\rho(q)x}=L_q\tau_xL_q^{-1}$, then
$\tau_x(v)=a(x)vb(x)^{-1}$ for smooth maps satisfying \eqref{eq:equivariance}.
\end{proposition}
\begin{proof}
The double cover $S^3\times S^3\to\SO(4)$ sends $(a,b)$ to $v\mapsto avb^{-1}$. Since $S^{n-1}$ is simply connected, $\tau$ has a smooth lift $(a,b)$. Equivariance implies
\[
(a(\rho(q)x),b(\rho(q)x))
=\epsilon(q,x)(qa(x)q^{-1},b(x)),\qquad \epsilon(q,x)\in\{1,-1\}.
\]
The sign is continuous on the connected space $S^3\times S(V)$ and equals one for $q=1$. It is therefore one everywhere.
The only other lift is $(-a,-b)$. Since $(-b)(-a)^{-1}=ba^{-1}$ and $b$ is invariant, both lifts give the same attaching map.
\end{proof}

\section{Quaternionic gluing and the Milnor--Novikov pairing}
\label{sec:plumbing}

Let $U$ be an oriented $p$-dimensional Euclidean space, $p\geq3$, and let $\tau:S^3\to\SO(U)$ be a representation. On $V=\HH\oplus U$ use
$\rho(q)(w,z)=(qw,\tau(q)z)$. The free set $w\neq0$ in $S(V)$ has coordinates
\begin{equation}\label{eq:freechart}
e_\tau(q,u)=\bigl(\sqrt{1-|u|^2}\,q,\tau(q)u\bigr),\qquad
q\in S^3,\quad u\in\operatorname{int}D^p.
\end{equation}
For a smooth $c:D^p\to S^3$ equal to one on a boundary collar, set
\[
a_c(e_\tau(q,u))=qc(u)q^{-1},\qquad b_c(e_\tau(q,u))=c(u).
\]
Their supports stay away from $w=0$, so extension by one is smooth. They satisfy \eqref{eq:equivariance}, and
\begin{equation}\label{eq:Fconjugation}
F_c=L_{b_c}\sigma_{a_c},\qquad
e_\tau^{-1}F_ce_\tau(q,u)=(c(u)qc(u)^{-1},u).
\end{equation}
Let $\Delta_\tau[c]\in\Theta_{p+4}$ be the resulting sphere class.
Theorem~\ref{thm:A} gives strong positivity, and $F_cF_d=F_{cd}$ shows that $\Delta_\tau$ is a homomorphism.

We recall the disk description of $\sigma_{p,3}$. For smooth maps
$\alpha:D^p\to\SO(3)$ and $\beta:D^3\to\SO(p)$ equal to the identity on collars of their boundaries, put
\[
A_\alpha(u,y)=(u,\alpha(u)y),\qquad
B_\beta(u,y)=(\beta(y)u,y).
\]
The commutator $A_\alpha^{-1}B_\beta^{-1}A_\alpha B_\beta$ is the identity near the boundary of $D^p\times D^3$. After rounding corners and extending by the identity, it defines $\sigma_{p,3}(\alpha,\beta)$. Equivalently this is the boundary of the plumbing of the stabilized vector bundles, with the convention of \cite[Section 2.1]{Wang}.

\begin{lemma}\label{lem:conjugation}
Let $f:D^d\to D^d$, $d\geq5$, be an orientation-preserving diffeomorphism equal to the identity near the boundary. If $h:D^d\to D^d$ is an orientation-preserving diffeomorphism, then $f$ and $hfh^{-1}$ define the same element of $\Theta_{d+1}$.
\end{lemma}
\begin{proof}
An ambient isotopy fixed near the boundary compresses the support of $f$ into a small interior disk $B$, without changing either clutching class. For sufficiently small $B$, its inclusion and $h|_B$ are isotopic through orientation-preserving interior embeddings: rescaling reduces to their derivatives, the centers can be joined by a path, and the oriented frames by a path in $\operatorname{GL}^+(d,\R)$. Shrinking the common disk keeps the embeddings in the interior. Isotopy extension gives an ambient isotopy $H_t$, fixed near the boundary, with $H_0=\Id$ and $H_1|_B=h|_B$. Then $H_tfH_t^{-1}$ is the required isotopy.
\end{proof}

\begin{proposition}\label{prop:plumbingcomparison}
With fixed orientation and commutator conventions,
\begin{equation}\label{eq:plumbingcomparison}
\Delta_\tau[c]=\pm\sigma_{p,3}([\Ad\circ c],[\tau]).
\end{equation}
The sign depends only on these conventions.
\end{proposition}
\begin{proof}
In the standard tube let
\[
e_0(q,u)=(\sqrt{1-|u|^2}\,q,u),\quad
T(q,u)=(q,\tau(q)u),\quad
C(q,u)=(c(u)qc(u)^{-1},u).
\]
Then $e_\tau=e_0T$, and $F_c$ is the identity extension of $TCT^{-1}$.
The identity extension of $C$ bounds the disk diffeomorphism
$(w,u)\mapsto(c(u)wc(u)^{-1},u)$, whose inverse uses $c^{-1}$. Removing this boundary map does not change the sphere class. We are left with the identity extension of
$K=TCT^{-1}C^{-1}$.

For this isotopy calculation, regard $\tau$ as a based map and homotope it to a representative equal to the identity near $q=1$. Every intermediate $T$ preserves $|u|$. The commutators have a common identity collar in the $u$ direction, and hence extend to an ambient isotopy. Quaternionic conjugation preserves caps about one, so the final commutator is also the identity on a cap about $q=1$.

Stereographic projection from one identifies $S^3\setminus\{1\}$ with $\operatorname{Im}\HH$ and intertwines conjugation with $\Ad$. Thus $C=A_{\Ad\circ c}$ and $T=B_\beta$, where $\beta(y)=\tau(q(y))$ equals $\Id$ for large $|y|$. Both maps preserve $|u|$ and $|y|$. The commutator is therefore supported inside a product disk with an identity collar. If $S=A^{-1}B^{-1}AB$, then
\[
K=BAB^{-1}A^{-1}=(BA)S^{-1}(BA)^{-1}.
\]
Choose a radial rounding preserved by $A$ and $B$. Lemma~\ref{lem:conjugation} removes the conjugation by $BA$; inversion changes the sphere class's sign. This proves \eqref{eq:plumbingcomparison} with the fixed disk marking.
\end{proof}

\begin{proof}[Proof of Theorem~\ref{thm:C}]
For $p\geq5$, take $U=\R^{p-4}\oplus\HH$ and
$\tau(q)=\Id_{\R^{p-4}}\oplus L_q$. Its class $\gamma_{3,p}$ generates
$\pi_3\SO(p)\cong\Z$: the quaternionic Hopf line over $S^4$ has second Chern number $\pm1$ and first Pontryagin number $\mp2$, giving the stable generator, already attained in $\SO(p)$ for $p\geq5$. The covering $\Ad:S^3\to\SO(3)$ is an isomorphism on $\pi_p$.

Write $\beta=m[\tau]$ and lift $\alpha\in\pi_p\SO(3)$ to $[c]\in\pi_pS^3$. Bilinearity gives
\[
\sigma_{p,3}(\alpha,\beta)
=\sigma_{p,3}(m\alpha,[\tau])=\pm\Delta_\tau[mc].
\]
The class $mc$ is represented by the pointwise $m$th power, allowing negative powers. All maps use the fixed representation $\R^{p-4}\oplus\HH^2$, so Theorem~\ref{thm:A} applies. Since the second factor is cyclic, the same argument realizes any finite sum of pairing values.
\end{proof}

\subsection{The generalized Eells--Kuiper invariant}
Let $\Ahat_m,L_m$ be the degree-$4m$ components of the $\Ahat$ and $L$ polynomials. Put
\[
a_m=\begin{cases}2&m\text{ odd},\\1&m\text{ even},\end{cases}
\qquad
t_m=-\frac1{2^{2m+1}(2^{2m-1}-1)},\qquad
N_m=\Ahat_m-t_mL_m.
\]
In these polynomials, $p_i$ denotes the $i$th Pontryagin class, distinct from the map $p_j:\Theta_j\to\coker J_j$. The coefficients of $p_m$ are
\[
[p_m]\Ahat_m=-\frac{|B_{2m}|}{2(2m)!},\qquad
[p_m]L_m=\frac{2^{2m}(2^{2m-1}-1)|B_{2m}|}{(2m)!},
\]
so $[p_m]N_m=0$. If a homotopy $(4m-1)$-sphere $\Sigma$ bounds a spin manifold $W$, the maps
$H^{4i}(W,\Sigma;\Q)\to H^{4i}(W;\Q)$ are isomorphisms for $0<i<m$. Let $\bar p_i$ be the unique relative lift of $p_i(TW)$. With the normalization of \cite{EK},
\begin{equation}\label{eq:EK}
\mu_m(\Sigma)=\frac1{a_m}\left(\pair{N_m(\bar p)}{[W,\Sigma]}+t_m\sgn W\right)
\pmod{\Z}.
\end{equation}
Every monomial in $N_m$ has at least two lower Pontryagin factors, so the relative evaluation is defined. Gluing two fillings changes this expression by $\Ahat(M)/a_m$ for a closed spin $4m$-manifold. This is an integer; in dimension $4m\equiv4\pmod8$, the spin Dirac index is even. Thus the value is independent of the filling.

\begin{theorem}\label{thm:plumbingmu}
For every $m\geq3$,
$\mu_m(\im\sigma_{4m-5,3})=0$.
\end{theorem}
\begin{proof}
For $\alpha\in\pi_{4m-5}\SO(3)$ and $\beta\in\pi_3\SO(4m-5)$, adjoining a trivial line gives bundles
$\xi_\alpha^4\to S^{4m-4}$ and $\xi_\beta^{4m-4}\to S^4$.
Their plumbing $W^{4m}$ bounds the marked pairing sphere and has homotopy type
$S^{4m-4}\vee S^4$ \cite[Section 2.1.1]{Wang}. Thus $H^2(W;\Z/2)=0$, so $W$ is spin, and $H^{2m}(W;\Q)=0$, so its signature vanishes.

On the zero sections,
$TW|_{S^{4m-4}}=TS^{4m-4}\oplus\xi_\alpha$ and
$TW|_{S^4}=TS^4\oplus\xi_\beta$.
The group $\pi_{4m-5}\SO(3)\cong\pi_{4m-5}S^3$ is finite, whereas
$\pi_{4m-5}\SO\cong\Z$ by Bott periodicity \cite{Bott}. Hence $\xi_\alpha$ is stably trivial. The tangent bundles of the spheres are stably trivial as well. Restriction to the two wedge summands gives
$p_j(W)=0$ for $j\geq2$ and $p_1(W)^2=0$. For the latter statement, $H^8(W)=0$ unless $m=3$; in that case restriction to $S^8$ detects degree eight and $p_1|_{S^8}=0$.

The relative-to-absolute cohomology isomorphisms give
$\bar p_j=0$ for $2\leq j<m$ and $\bar p_1^2=0$. Every relative monomial of $N_m$ therefore vanishes, including the remaining possibility $\bar p_1^m$. Formula~\eqref{eq:EK} proves the assertion.
\end{proof}

\begin{corollary}\label{cor:plumbing11}
The homomorphism $\sigma_{7,3}:\pi_7\SO(3)\otimes\pi_3\SO(7)\to\Theta_{11}$ is zero.
\end{corollary}
\begin{proof}
Here $a_3=2$, $t_3=-1/3968$, and
\[
\mu_3(\partial W)=
\frac{-3\pair{\bar p_1^3}{[W,\partial W]}
+4\pair{\bar p_1\bar p_2}{[W,\partial W]}-24\sgn W}{190464}\pmod{\Z}.
\]
The classical calculation is $\Theta_{11}=bP_{12}\cong\Z/992$ \cite{KM,EK}. A parallelizable plumbing of signature eight represents a generator and has $\mu_3=-1/992$. Thus $\mu_3$ is injective, and Theorem~\ref{thm:plumbingmu} gives the claim.
\end{proof}

\subsection{The order-two fifteen-sphere}
Take $p=11$, $U=\R^7\oplus\HH$, and
$c=\epsilon_3\in\pi_{11}S^3\cong\Z/2$, the unstable representative of $\epsilon\in\pi_8^S$. Set $\Sigma^{15}=\Delta_\tau[c]$.
Wang's calculation \cite[Proposition 3.6]{Wang} gives
\begin{equation}\label{eq:wanginput}
p_{15}\bigl(\sigma_{11,3}(\widetilde t_3\epsilon_3,9\gamma_{3,11})\bigr)
=[\eta\kappa]\neq0.
\end{equation}
Here $J:\pi_k\SO(\ell)\to\pi_{k+\ell}S^\ell$ is the unstable $J$-homomorphism and $\epsilon_6=E^3\epsilon_3$. In this calculation, $\nu\in(\pi_3^S)_{(2)}$ and $\nu'\in(\pi_6S^3)_{(2)}$ are the two-primary generators of orders eight and four, chosen so that $\Sigma^\infty\nu'=2\nu$. The calculation uses
\[
J(\widetilde t_3\epsilon_3)=\nu'\epsilon_6,\qquad
\Sigma^\infty\nu'=2\nu,\qquad
q\langle\nu,2\nu,\epsilon\rangle=\{[\eta\kappa]\},
\]
where $q$ is reduction modulo $\im J$ and the bracket indeterminacy is
$\nu\pi_{12}^S+\pi_7^S\epsilon$.

The class $\widetilde t_3$ is an odd multiple of the covering generator in $\pi_3\SO(3)$, as its unstable $J$-image has odd $\nu'$-coefficient on the two-primary summand. Precomposition preserves the pointwise group law on maps to $\SO(3)$; since $\epsilon_3$ has order two,
$[\Ad\circ\epsilon_3]=[\widetilde t_3\epsilon_3]$. Also $[\tau]=\pm\gamma_{3,11}$, and bilinearity gives
\[
\sigma_{11,3}(\Ad_*\epsilon_3,\gamma_{3,11})
=\sigma_{11,3}(\Ad_*\epsilon_3,9\gamma_{3,11}).
\]
Proposition~\ref{prop:plumbingcomparison} gives the following equality in $\Theta_{15}$:
\[
[\Sigma^{15}]=\pm\sigma_{11,3}(\Ad_*\epsilon_3,\gamma_{3,11})
=\pm\sigma_{11,3}(\widetilde t_3\epsilon_3,9\gamma_{3,11}).
\]
By \eqref{eq:wanginput}, its normal invariant is
$p_{15}([\Sigma^{15}])=[\eta\kappa]\ne0$. Moreover,
$2[\Sigma^{15}]=0$ because $\Delta_\tau$ is a homomorphism. Its order is exactly two,
it lies outside $bP_{16}$, and Theorem~\ref{thm:plumbingmu} gives
$\mu_4(\Sigma^{15})=0$. Equation~\eqref{eq:Fconjugation} supplies the strongly
positive metric, proving the fifteen-dimensional part of
Corollary~\ref{cor:nonbounding}.

\section{Homotopy spheres in dimensions seven to ten}
\label{sec:models}

We apply Theorem~\ref{thm:A} to the attaching maps of Dur\'an--P\"uttmann--Rigas \cite{DPR}, Speran\c ca \cite{Speranca}, and He--Liu--Yau \cite{HLY9}.

\subsection{Seven and eight dimensions}
For seven dimensions use $V=\operatorname{Im}\HH\oplus\HH$ and
$\rho(q)(p,w)=(qpq^{-1},qwq^{-1})$. The Blakers--Massey map is
\[
b(p,w)=\frac w{|w|}e^{\pi p}\frac{\bar w}{|w|}\quad(w\neq0).
\]
It is smooth across $w=0$. Indeed, with $s=|p|^2$, its expression is
\[
\cos(\pi\sqrt s)+\frac{\sin(\pi\sqrt s)}{\sqrt s(1-s)}wp\bar w.
\]
The power series at $s=0$, and the simple zero of $\sin(\pi\sqrt s)$ at $s=1$, show that both coefficients extend smoothly. Quaternionic conjugation in this formula proves equivariance. For every $j\in\Z$, $b^j$ is equivariant and
$\sigma_{b^j}(x)=b(x)^{-j}xb(x)^j=\sigma_b^j(x)$. The marked identifications of \cite[Theorem 1 and Section 4]{DPR} give the class $j\bmod28$ in $\Theta_7$. Taking $b^j$ as the conjugation-equivariant transition and the constant map $1$ as the invariant transition in Theorem~\ref{thm:A} realizes every seven-sphere.

In dimension eight, Speran\c ca's model \cite[Theorem 1 and Section 2.1]{Speranca} pulls the first-column bundle $\Sp(2)\to S^7$ back by
\[
f_8(\ell,w,z)=\frac{(\ell+wi\bar w,z)}{\sqrt{\ell^2+|w|^4+|z|^2}},
\qquad(\ell,w,z)\in S(\R\oplus\HH\oplus\HH),
\]
where $i$ is a fixed unit imaginary quaternion.
For $s=|w|^2$, the denominator squared is $1-s+s^2\geq3/4$. The base action is
$q\cdot(\ell,w,z)=(\ell,qw,qzq^{-1})$. Write a point of the pullback as $(x,v_1,v_2)$, where $(v_1,v_2)\in\Sp(2)$ and $v_1=f_8(x)$. The free auxiliary action is
\[
q\star(x,v_1,v_2)=(q\cdot x,qv_1q^{-1},qv_2).
\]
At the two poles $(\pm1,0,0)$ choose $v_2=(0,1)$. Auxiliary multiplication there agrees with principal right multiplication. Average a principal connection and extend these choices by radial parallel transport. If $s_0$ is the chosen point over a pole and $\gamma_y$ is the radial path to $y$, then $q\star s_0=s_0q$ and $q\gamma_y=\gamma_{q\cdot y}$. Invariance of the connection and its principal equivariance give
\[
q\star\operatorname{PT}_{\gamma_y}(s_0)
=\operatorname{PT}_{\gamma_{q\cdot y}}(s_0q)
=\operatorname{PT}_{\gamma_{q\cdot y}}(s_0)q.
\]
Radial paths are smooth in Cartesian disk parameters, so the sections $s_\pm$ are smooth also at the poles. Their charts have auxiliary action $(y,u)\mapsto(q\cdot y,qu)$, and comparison of the two formulas $q\star s_\pm(y)=s_\pm(q\cdot y)q$ makes their transition conjugation-equivariant. This argument will also apply to the ten-dimensional model below. The equatorial representation is
\[
V_1=\R\oplus\HH\oplus\operatorname{Im}\HH,\qquad
q\cdot(a,w,z_0)=(a,qw,qz_0q^{-1}).
\]
The quotient attaching map is a reentrance map, up to inversion. The marked transition comparison is also given in \cite[Lemma 4.7]{HLY9}. Speran\c ca identifies the quotient with the unique exotic eight-sphere; inversion does not change its class in $\Theta_8\cong\Z/2$. Theorem~\ref{thm:A} supplies strong positivity, and the standard sphere has its round metric.

\subsection{Nine-spheres with vanishing Dirac index}
Let $\kappa_9$ be the boundary of the plumbing of two tangent disk bundles of $S^5$. Fix $c:D^5\to S^3$ representing $\eta_3\eta_4\in\pi_5S^3\cong\Z/2$, and arrange $c(u)=1$ for $|u|\geq r_0<1$. Use
\[
\begin{aligned}
V_\kappa&=\R\oplus\HH\oplus\HH,&
\rho_\kappa(h)(t,w,z)&=(t,hw,hz),\\
V_\lambda&=\R^2\oplus\HH\oplus\operatorname{Im}\HH,&
\rho_\lambda(h)(a,w,z)&=(a,hw,hzh^{-1}).
\end{aligned}
\]
Their free charts are
\[
e_\kappa(q,t,v)=\bigl(t,\sqrt{1-t^2-|v|^2}\,q,qv\bigr),\qquad
e_\lambda(q,a,v)=\bigl(a,\sqrt{1-|a|^2-|v|^2}\,q,qvq^{-1}\bigr).
\]
Writing $u$ for the five normal coordinates, define
$\beta_\kappa(e_\kappa(q,u))=qc(u)q^{-1}$ and
$\beta_\lambda(e_\lambda(q,u))=qc(u)q^{-1}$. Both extend smoothly by one and are equivariant. If $J_\beta=\sigma_\beta^{-1}$, then
\[
e_\kappa^{-1}J_{\beta_\kappa}e_\kappa(q,u)
=e_\lambda^{-1}J_{\beta_\lambda}e_\lambda(q,u)
=(qc(u),u).
\]
Although the coordinate expressions agree, their normal framings differ. Relative to the product chart, the framings are
\[
\tau_1=\Id_{\R}\oplus L_q,\qquad
\tau_2=\Id_{\R^2}\oplus\Ad_q,
\qquad [\tau_2]=2[\tau_1]\quad\text{in }\pi_3\SO(5)
\]
by \cite[Lemma 3.4]{HLY9}. He--Liu--Yau identify the first marked sphere in \cite[Proposition~4.3]{HLY9}. For the second, their equations (4.28)--(4.31) identify the attaching map, and their Proposition~4.8 computes its normal invariant and Dirac index. Thus
\[
[\Sigma_{J_{\beta_\kappa}}]=\kappa_9,\qquad
[\Sigma_{J_{\beta_\lambda}}]=\lambda,\qquad
p_9(\lambda)=[\eta\epsilon]=[\nu^3]\neq0,\qquad\alpha(\lambda)=0.
\]
The class $\lambda\in\Theta_9$ is specified by this attaching map. Explicitly, let $\Phi$ extend a relative diffeomorphism of $S^3\times D^5$ by the identity in the product chart and then form its sphere, and let $A$ act by conjugation with $(q,u)\mapsto(q,\tau_1(q)u)$. For $R(q,u)=(qc(u),u)$ and $L(q,u)=(c(u)q,u)$, the cited identifications are $\Phi(AR)=\kappa_9$ and $\Phi(A^2R)=\lambda$ as oriented sphere classes.

For the third class use $V_\kappa$ and, for $w\neq0$, put
$b_\kappa(t,w,z)=c(t,q^{-1}z)$ with $q=w/|w|$. If the value is not one, then
$t^2+|z|^2<r_0^2$, so $|w|^2>1-r_0^2$. The map therefore extends smoothly by one near $w=0$ and is invariant. It satisfies
$e_\kappa^{-1}L_{b_\kappa}e_\kappa(q,u)=(c(u)q,u)$.
The framing and inversion comparison in \cite[Theorem 5.3 and Corollary 5.4]{HLY9} identifies its class in $\Theta_9$ as $\kappa_9+\lambda$. The attaching maps are therefore
\begin{center}
\begin{tabular}{@{}ccc@{}}
\toprule
Class&Representation&Attaching map\\
\midrule
$\kappa_9$&$V_\kappa$&$\sigma_{\beta_\kappa}^{-1}$\\
$\lambda$&$V_\lambda$&$\sigma_{\beta_\lambda}^{-1}$\\
$\kappa_9+\lambda$&$V_\kappa$&$L_{b_\kappa}$\\
\bottomrule
\end{tabular}
\end{center}
Each map satisfies Theorem~\ref{thm:A}. All four classes can also be realized using the single representation $\rho_\kappa$: the maps $\Id$, $\sigma_{\beta_\kappa}$, $L_{b_\kappa}$, and $L_{b_\kappa}\sigma_{\beta_\kappa}$ represent $0$, $\kappa_9$, $\kappa_9+\lambda$, and $\lambda$, respectively, since $2\kappa_9=0$.

\begin{theorem}\label{thm:nine}
A homotopy nine-sphere admits strongly positive curvature if and only if its real Dirac index vanishes.
\end{theorem}
\begin{proof}
The classification and index calculation give
$\Theta_9\cong(\Z/2)^3$ and
$\ker\alpha=\{0,\kappa_9,\lambda,\kappa_9+\lambda\}$; see
\cite[Appendix A]{CS}, \cite[Appendix C]{Wang}, and \cite[Section 2]{HLY9}.
The three maps above and the round sphere establish existence. Conversely homotopy spheres are spin. Strong positivity implies positive scalar curvature, and the Lichnerowicz formula
$D^2=\nabla^*\nabla+\scal/4$ makes the spin Dirac operator invertible. Its real index vanishes \cite{Hitchin}.
\end{proof}

\subsection{Families of attaching maps and the ten-dimensional case}
For $r\geq0$ define
\[
V_r=\R^r\oplus\HH\oplus\operatorname{Im}\HH,\qquad
\rho_r(q)(u,w,z)=(u,qw,qzq^{-1}).
\]
On the free part of $S(V_r)=S^{r+6}$ use
\begin{equation}\label{eq:mixedchart}
\psi_r(q,u,v)=
\bigl(u,\sqrt{1-|u|^2-|v|^2}\,q,qvq^{-1}\bigr),
\quad (u,v)\in\operatorname{int}D^{r+3}.
\end{equation}
For $c:D^{r+3}\to S^3$ constant equal to one near the boundary, set
\begin{equation}\label{eq:betac}
\beta_c(\psi_r(q,u,v))=qc(u,v)q^{-1}
\end{equation}
and extend by one. It is smooth and equivariant, and
\begin{equation}\label{eq:mixedaction}
\sigma_{\beta_c}\psi_r(q,u,v)=\psi_r(qc(u,v)^{-1},u,v).
\end{equation}
A relative homotopy of $c$ gives an isotopy of attaching maps. This defines
$\mathcal R_r:\pi_{r+3}S^3\to\Theta_{r+7}$.

Fix $0<\sigma<1$ and, with the $C^\infty$ topology, let
$\mathcal G_c=\{c\in C^\infty(D^3,S^3):c(v)=1\text{ for }|v|\geq\sigma\}$.
Relative smoothing in both the parameter and disk variables, followed by collar compression, identifies
$\pi_r\mathcal G_c=\pi_{r+3}S^3$. On $S^6=S(V_0)$ define
$T(c)\psi_0(q,v)=\psi_0(qc(v)^{-1},v)$.
These maps fix $\{|z|>\sigma\}$. Delete a round cap whose closure lies in this region and identify its complement with $D^6$. Restriction gives a fixed continuous homomorphism
\[
T:\mathcal G_c\longrightarrow\mathcal D:=\Diff_\partial(D^6),\qquad
T(c_1)T(c_2)=T(c_1c_2).
\]
Indeed the composition sends $q$ to $qc_2^{-1}c_1^{-1}=q(c_1c_2)^{-1}$.

Let $\Lambda_r:\pi_r\mathcal D\to\Theta_{r+7}$ be the Gromoll map
\cite{Gromoll,CS}: a family $f_u$, identity near the parameter boundary, gives the product-disk map $(u,x)\mapsto(u,f_u(x))$; round the corners in its identity collar and extend to the boundary sphere.

\begin{lemma}\label{lem:markedfamily}
For $r\geq1$, $\mathcal R_r=\varepsilon_r\Lambda_rT_*$, where
$\varepsilon_r\in\{1,-1\}$ depends only on the fixed chart orientation. In particular $\mathcal R_r$ is a homomorphism.
\end{lemma}
\begin{proof}
Represent a class by $c:D^r\times D^3\to S^3$, equal to one near the product boundary. Compress its support into
$|u|<u_*<1$, $|v|<d_*<\sigma\sqrt{1-u_*^2}$, then extend by one to $D^{r+3}$.
Put $s(u)=\sqrt{1-|u|^2}$. On a latitude $(u,s(u)y)$, formula~\eqref{eq:mixedaction} becomes
$(u,y)\mapsto(u,T(c_u)y)$, where $c_u(v)=c(u,s(u)v)$.
The homotopy
$c_{u,t}(v)=c(u,(1-t+t\sqrt{1-|u|^2})v)$
keeps support within radius $\sigma$ and joins the original family to $c_u$. It is identically one for $|u|>u_*$, so it is smooth near the parameter boundary.

Choose $u_*<u_1<1$ and the fixed chart $j:D^6\to S^6$ on the cap complement. The embedding
$(u,x)\mapsto(u,\sqrt{1-|u|^2}j(x))$ of $D^r(u_1)\times D^6$ contains the support and has scale bounded away from zero. In this chart the attaching map is exactly the Gromoll product of $T(c_u)$. Rounding in the common identity collar gives the statement, with its fixed orientation sign.
\end{proof}

\begin{lemma}\label{lem:supportednormalization}
For $r\geq2$, every smooth equivariant $\beta:S(V_r)\to S^3$ is, after possible multiplication by $-1$, smoothly equivariantly homotopic to a supported map \eqref{eq:betac}. Both operations preserve its oriented clutched-sphere class.
\end{lemma}
\begin{proof}
The nonfree set is the linear subsphere $F=\{w=0\}$. For $|u|<1$, write $z=\sqrt{1-|u|^2}\,n$ with $n\in S^2$. The stabilizer is the circle commuting with $n$, so equivariance gives
\[
\beta(u,0,z)=\cos\theta(u)+\sin\theta(u)n.
\]
The phase defines a continuous map $D^r\to S^1$ and has a real lift. On the connected boundary $S^{r-1}$ its value lies in $\pi\Z$ and is constant. Multiplying $\beta$ by $-1$ if necessary, and changing the lift by an integral multiple of $2\pi$, makes $\theta=0$ there. Define on $F$
\[
H_t(u,0,z)=\cos((1-t)\theta(u))+\sin((1-t)\theta(u))n.
\]
This is a smooth equivariant homotopy from $\beta|_F$ to one. Near $z=0$, the phase $\theta$ is small and the expression equals $\exp((1-t)\log(\beta|_F))$ for the smooth principal quaternionic logarithm. Away from $z=0$, the lifted phase and $n$ are smooth.

Extend this homotopy to an invariant tubular neighborhood $U$ of $F$. The equivariant tubular projection $\pi:U\to F$ is
\[
\pi(u,w,z)=\frac{(u,0,z)}{\sqrt{1-|w|^2}}.
\]
Choose an invariant smooth function $\chi$ supported in $U$ and equal to one near $F$. Set $\widetilde\beta_t=\beta$ outside $U$, and on $U$ define
\begin{equation}\label{eq:explicitnormalization}
\widetilde\beta_t(x)=\beta(x)\beta(\pi x)^{-1}H_{t\chi(x)}(\pi x)
\quad(x\in U).
\end{equation}
Where $\chi=0$, the two final factors cancel; thus the formula is smooth across the edge of $U$. It is equivariant, starts at $\beta$, and restricts to $H_t$ on $F$. In particular $\widetilde\beta_1=1$ on $F$.

On a smaller invariant neighborhood $U'$ of $F$, $\widetilde\beta_1$ has a smooth principal logarithm. Choose an invariant cutoff $\zeta$ supported in $U'$ and equal to one near $F$. A second smooth equivariant homotopy is
\[
\exp\bigl((1-s\zeta(x))\log\widetilde\beta_1(x)\bigr)
\quad(x\in U'),\qquad 0\leq s\leq1,
\]
continued by $\widetilde\beta_1$ outside $U'$. Its endpoint equals one on a neighborhood of $F$. Reparametrize both homotopies to be stationary near their endpoints and concatenate them. The endpoint is of the form \eqref{eq:betac}, with $c=1$ on a boundary collar of $D^{r+3}$, because the free-chart boundary approaches $F$.

Every intermediate reentrance map is a diffeomorphism, so the smooth homotopy gives an isotopy of attaching maps and preserves its class in $\Theta_{r+7}$. Multiplication by $-1$ composes the attaching map with $\rho_r(-1)(u,w,z)=(u,-w,z)$, an orientation-preserving linear map extending over the disk.
\end{proof}

Speran\c ca's ten-dimensional construction uses
$S^{10}\subset\operatorname{Im}\HH_p\oplus\HH_w\oplus\HH_x$ with action
$q\cdot(p,w,x)=(p,qw,qxq^{-1})$. The Blakers--Massey formula satisfies
$b(p,qw)=qb(p,w)q^{-1}$. To obtain a smooth representative of its radial join with the identity, put $t=|(p,w)|$, choose $0<e<1/8$, and a smooth function $\chi(t)$ with $0\leq\chi(t)\leq t$, flat and zero for $t\leq e$, positive for $t>e$, and equal to $t$ for $t\geq2e$. Set
\[
B(p,w)=\chi(t)b(p/t,w/t),\qquad
f_{10}(p,w,x)=\frac{(B(p,w),x)}{\sqrt{\chi(t)^2+|x|^2}},
\]
with $B=0$ on $t\leq e$. The denominator never vanishes: if $x=0$, then $t=1$ and $\chi(t)=1$. Let $f_0=(t\,b(p/t,w/t),x)$ denote the continuous radial join, with first component zero at $t=0$. Before normalization, the displayed numerator differs from $f_0$ by at most $2e$. Since $|f_0|=1$, normalization gives
\[
\|f_{10}-f_0\|_{C^0}\leq4e<1/2.
\]
Speran\c ca explicitly uses a smooth equivariant replacement of this join in \cite[Section~2.1, following (2.10)]{Speranca}. Choose such a representative $f_{\rm ref}$ with $\|f_{\rm ref}-f_0\|_{C^0}<1/2$. The normalized straight-line homotopy between $f_{10}$ and $f_{\rm ref}$ is smooth and equivariant: their pointwise distance is less than one, so its numerator never vanishes. Its pullback of $\Sp(2)$ over $S^{10}\times[0,1]$ is therefore a smooth principal bundle with the commuting auxiliary action. Average a principal connection under that compact action. Parallel transport in the interval direction gives a principal-bundle diffeomorphism commuting with the auxiliary action, and hence a diffeomorphism of the quotient endpoints. This applies the cited smooth-type identification to the explicit $f_{10}$.

In the pullback of $\Sp(2)\to S^7$, principal right multiplication sends $v_2$ to $v_2h$, and the auxiliary action is
$q\star(y,v_1,v_2)=(q\cdot y,qv_1q^{-1},qv_2)$.
Its quotient represents a generator of the index-two subgroup of
$\Theta_{10}\cong\Z/6$ \cite[Theorem 1]{Speranca}.
Cut along $\operatorname{Re}x=0$. At $x=\pm1$ take $v_1=(0,\pm1)$ and $v_2=(1,0)$. Auxiliary multiplication agrees with principal right multiplication there. An averaged connection and meridional parallel transport give sections
$q\star s_\pm(y)=s_\pm(q\cdot y)q$.
Both charts therefore have action $(y,u)\mapsto(q\cdot y,qu)$, and a conjugation-equivariant transition with equatorial representation
$\R^3\oplus\HH\oplus\operatorname{Im}\HH=V_3$.
Lemma~\ref{lem:supportednormalization} puts this order-three sphere in $\im\mathcal R_3$.

Since $\pi_6S^3=\Z/12\{b\}$, the class
\begin{equation}\label{eq:sigma10}
\sigma_{10}:=\mathcal R_3[4b]
\end{equation}
has order three: some multiple of $\mathcal R_3[b]$ has nonzero three-primary component; multiplication by four kills its possible two-primary component and is a unit modulo three.
The real Dirac index
\[
\alpha:\Theta_{10}\cong\Z/6\longrightarrow KO_{10}(\mathrm{pt})\cong\Z/2
\]
is surjective \cite[Theorem~1.1, $j=1$]{CS}. Its kernel is therefore the unique subgroup of order three, with nonzero elements $\pm\sigma_{10}$. Powers of the same transition and Theorem~\ref{thm:A} give strongly positive curvature on these two classes. The standard sphere has its round metric, and the Lichnerowicz formula excludes the other three classes.

\section{Precomposition in the Gromoll filtration}
\label{sec:families}

Wang realized the order-three subgroup of $\Theta_{10}$ by rank-three plumbing \cite[Proposition~3.4(a)]{Wang} and obtained a generator of $\Theta_{13}$ by Gromoll precomposition \cite[proof of Corollary~3.5]{Wang}. The class $\sigma_{10}$ in \eqref{eq:sigma10} is realized through the fixed homomorphism $T:\mathcal G_c\to\mathcal D$. Precomposing its parameter map gives transitions of the form \eqref{eq:betac} in dimensions thirteen and twenty-three.

\subsection{Naturality of the marked family}
The smoothing comparison used here is the based Morlet map
$\mathcal M_6:\mathcal D\to\Omega^7(\PL_6/O_6)$ and the stabilization
$S:\PL_6/O_6\to\PL/O$ \cite[Theorem 2.3 and Lemmas 2.5, 2.7]{CS}.

\begin{lemma}\label{lem:naturality}
For based maps $f:S^r\to\mathcal D$ and $u:S^s\to S^r$,
\begin{equation}\label{eq:naturality}
\Psi_{s+7}\Lambda_s[f\circ u]
=\bigl(\Psi_{r+7}\Lambda_r[f]\bigr)\circ\Sigma^7u.
\end{equation}
\end{lemma}
\begin{proof}
Iterating the stabilization square in \cite[Lemma 2.5]{CS} and applying the cited comparison and smoothing isomorphism gives
$\Psi_{r+7}\Lambda_r=S_*\operatorname{adj}(\mathcal M_6)_*$ on $\pi_r\mathcal D$.
Under loop-space adjunction, precomposition by $u$ becomes precomposition by
$u\wedge\Id_{S^7}=\Sigma^7u$. Stabilization commutes with this operation, proving the formula.
\end{proof}

Combining Lemmas~\ref{lem:markedfamily} and \ref{lem:naturality} gives
\begin{equation}\label{eq:familycomposition}
\Psi_{s+7}\mathcal R_s[c\circ\Sigma^3u]
=\pm(\Psi_{r+7}\mathcal R_r[c])\circ\Sigma^7u,
\qquad c\in\pi_{r+3}S^3,\quad u:S^s\to S^r.
\end{equation}
The signs depend on the fixed product orientations.

\subsection{All thirteen-spheres}
Let $b:S^6\to S^3$ represent a Blakers--Massey generator, and put $a=b^4$, the fourth pointwise power, so that $[a]=4[b]$ in $\pi_6S^3$. Define
\begin{equation}\label{eq:c13}
c_{13}=a\circ\Sigma^3a:S^9\longrightarrow S^3.
\end{equation}

\begin{theorem}\label{thm:thirteen}
The class $\mathcal R_6[c_{13}]$ generates $\Theta_{13}\cong\Z/3$. In particular every homotopy thirteen-sphere admits strongly positive curvature.
\end{theorem}
\begin{proof}
We use the stable three-primary calculations
\begin{equation}\label{eq:threeprimary}
(\pi_{10}^S)_{(3)}=\Z/3\{\beta_1\},\qquad
\pi_{13}^S=\Z/3\{\alpha_1\beta_1\},\qquad\alpha_1\beta_1\neq0
\end{equation}
from \cite[Chapter XIII, (13.11)]{Toda}. The stable suspension of $a$ is a nonzero multiple of $\alpha_1\in\pi_3^S$; see \cite[Lemma 13.5 and Proposition 13.6]{Toda}. This class survives suspension by the EHP sequences
\[
\pi_8S^7\longrightarrow\pi_6S^3\xrightarrow{E}\pi_7S^4,\qquad
\pi_9S^9\xrightarrow{P}\pi_7S^4\xrightarrow{E}\pi_8S^5.
\]
The first group is $\Z/2$, so the first suspension is injective on three-primary torsion. In the second sequence $P(1)=[\iota_4,\iota_4]$ has Hopf invariant two; its cyclic image contains no nonzero torsion. The second suspension is injective on torsion, and $\pi_8S^5$ is stable by Freudenthal. Thus $\Sigma^7a:S^{13}\to S^{10}$ represents a nonzero three-primary stable class.

For the maps $\PL/O\xrightarrow{p}G/O\xleftarrow{q}G$, the normal invariant satisfies
$p_*\Psi_j=\bar q_jp_j$, where $\bar q_j:\coker J_j\to\pi_j(G/O)$ is induced by $q$ \cite[Proposition 2.10]{CS}. The groups
\[
\Theta_{10}\cong\Z/6,\quad bP_{11}=0,\qquad
\Theta_{13}\cong\Z/3,\quad bP_{14}=0
\]
and the zero three-primary $J$-images in these degrees identify the three-primary smoothing classes with the displayed stable classes \cite[Appendix C]{Wang}. These maps commute with precomposition.
Consequently the nonzero three-primary class $\Psi_{10}\sigma_{10}$ remains nonzero after precomposition by $\Sigma^7a$: its image is a nonzero multiple of
$q_*(\beta_1\alpha_1)=q_*(\alpha_1\beta_1)$. The sign is positive since $10\cdot3$ is even.

Let $f:S^3\to\mathcal G_c$ be adjoint to $c_{10}=a$. The composite $f\circ a:S^6\to\mathcal G_c$ is adjoint to \eqref{eq:c13}, and
$T\circ(f\circ a)=(T\circ f)\circ a$ because $T$ is one fixed based map. Hence
\[
\Psi_{13}\mathcal R_6[c_{13}]
=\pm(\Psi_{10}\sigma_{10})\circ\Sigma^7a\neq0.
\]
This generates $\Theta_{13}$. Represent $c_{13}$ on $D^9$, constant on a boundary collar, and use \eqref{eq:betac} with representation
$V_6=\R^6\oplus\HH\oplus\operatorname{Im}\HH$.
The transitions $1,\beta_{c_{13}},(\beta_{c_{13}})^2$ give all three oriented classes. Theorem~\ref{thm:A} proves the curvature assertion.
\end{proof}

Together with Section~\ref{sec:models}, this proves Corollary~\ref{cor:low}.

\subsection{An order-three twenty-three-sphere}
Toda constructs
$\beta_1(5)\in\pi_{15}S^5$ and
$\beta_1(j)=E^{j-5}\beta_1(5)$ for $j\geq5$.
By \cite[Theorem 13.9]{Toda}, the first class has order nine, and
$\beta_1(2m+1)$ generates the three-primary part of $\pi_{2m+11}S^{2m+1}$ for $m\geq3$. In particular
$u=\beta_1(6):S^{16}\to S^6$ stabilizes to $\beta_1\in\pi_{10}^S$, and $\Sigma^7u=\beta_1(13)$ is in the stable range.
This suspension trajectory, from $\Z/9$ to a surviving $\Z/3$ summand, is displayed explicitly in \cite[p.~1561, Table~1]{Koschorke}.

Using the same $c_{13}$ and the same mixed family, put
\begin{equation}\label{eq:c23}
c_{23}=c_{13}\circ\Sigma^3\beta_1(6):S^{19}\to S^3,\qquad
\Sigma^{23}=\mathcal R_{16}[c_{23}].
\end{equation}
A smooth representative on $D^{19}$ constant near the boundary gives the transition
$\beta_{c_{23}}$ on $S(V_{16})=S^{22}$.
Equation~\eqref{eq:familycomposition}, followed by the normal-invariant maps, gives
\[
p_{23}(\Sigma^{23})
=\pm[(\alpha_1\beta_1)\beta_1]=\pm[\alpha_1\beta_1^2].
\]
The product is nonzero of order three in $\coker J_{23}$ by
\cite[Theorem 1.1.14]{Ravenel}, taking $p=3$ and $q=2p-2=4$ there; its degree is $(2p+1)q-5=23$. Hence the sphere is nonstandard and outside $bP_{24}$.

Pointwise multiplication of maps to $S^3$ commutes with precomposition. Since $[a]=4[b]$ has order three in $\pi_6S^3$, the definitions of $c_{13}$ and $c_{23}$ give $3[c_{13}]=0$ and $3[c_{23}]=0$.
The homomorphism $\mathcal R_{16}$ therefore gives $3[\Sigma^{23}]=0$. Its nonzero normal invariant proves that its order in $\Theta_{23}$ is exactly three.
The model \eqref{eq:c23} uses a single conjugation-equivariant transition and has positive sectional curvature by Galaz-Garc\'ia's theorem \cite[Theorem~2.2]{GGinfinite}. Theorem~\ref{thm:A} gives strong positivity for the transition and its inverse. This proves Corollary~\ref{cor:nonbounding}.

\section{Characteristic numbers and further families}\label{sec:further}
We apply Galaz-Garc\'ia's characteristic-number formula \cite{GGinfinite} to a family of quaternionic representations. For $b\geq2$ let
\[W_{3,b}=\R^3\oplus\HH^b,\qquad \rho_b(q)(u,w)=(u,qw),
\]
and let $\mathcal G_{b-1}$ be the gauge group of the quaternionic Hopf bundle over $\HH P^{b-1}$. In this section we write $\mu=\mu_{b+1}$ and $\Sigma_{\rho_b,a}=\Sigma_{\rho_b,a,1}=\Sigma_{\sigma_a}$, with the product orientation on $\R^3\oplus\HH^b$; this agrees with the attaching convention in \cite[Section~2.1]{GGinfinite}.

A conjugation-equivariant transition can be normalized to equal one near the fixed sphere $S(\R^3)$: its value there is a constant in $\{1,-1\}$, multiplication by $-1$ composes its attaching map with a disk-extending linear map, and a logarithm with an invariant cutoff gives the claimed normalization. Such a transition is a based family $D^3\to\mathcal G_{b-1}$, constant near the parameter boundary. Conversely, relative smoothing turns a family into a smooth transition. Evaluation on a fixed Hopf fiber gives its slice degree $k\in\pi_3S^3=\Z$.

\subsection{Realizable degrees and characteristic numbers}
We first construct transitions with a prescribed nonzero slice degree, following \cite[Lemma~4.2 and Proposition~4.3]{GGinfinite}. Let $\mathcal G_j=\operatorname{Map}_{S^3}(S^{4j+3},S^3_{\mathrm{conj}})$, the gauge group over $\HH P^j$, and put
\begin{equation}\label{eq:realizeddegree}
e_j=\exp\pi_{4j+2}(S^3),\qquad k_0(b)=\prod_{j=1}^{b-1}e_j.
\end{equation}
Here $\exp A$ is the exponent of a finite group. Restriction over the subcomplex $\HH P^{j-1}\subset\HH P^j$ is a fibration. To see the lifting property, regard gauge transformations as sections of the bundle with fiber $S^3$ and conjugation transition functions. Trivialize its pullback to the characteristic disk $D^{4j}$ of the top cell. A lift already given at time zero, together with the prescribed homotopy on the lower skeleton, gives compatible maps on
$D^{4j}\times\{0\}\cup\partial D^{4j}\times[0,1]$. The homotopy extension property of the disk--boundary pair extends these maps over $D^{4j}\times[0,1]$, also with auxiliary parameters, and they glue to the required section homotopy. The fiber over the identity section consists of maps $(D^{4j},\partial D^{4j})\to(S^3,1)$, since conjugation preserves the identity. It is therefore $\operatorname{Map}_*(S^{4j},S^3)$. Its $\pi_2$ is $\pi_{4j+2}S^3$, and the exact sequence contains
\[
\pi_3\mathcal G_j\longrightarrow\pi_3\mathcal G_{j-1}\xrightarrow{\partial_j}\pi_{4j+2}S^3.
\]
For every $x\in\pi_3\mathcal G_{j-1}$, the class $e_jx$ has zero boundary and lifts. Starting with the generator of $\pi_3\mathcal G_0=\pi_3S^3=\Z$ and lifting successively shows that evaluation from $\pi_3\mathcal G_{b-1}$ realizes $k_0(b)$. Relative smoothing supplies the required smooth transition.

By \cite[Theorem~3.4 and Proposition~3.23]{GGinfinite},
\begin{equation}\label{eq:externalformula}
\mu(\Sigma_{\rho_b,a})=k(a)r_b\quad\text{in }\Q/\Z.
\end{equation}
For $m=b+1$ and $a_m$ as in \eqref{eq:EK}, the coefficient is explicitly
\begin{equation}\label{eq:rbclosed}
r_b=\frac1{a_m}[y^{2m}]\left(
\frac{y\sqrt{1+y^2/4}}{2\operatorname{arsinh}(y/2)}
+\frac{y}{2^{2m+1}(2^{2m-1}-1)(1+y^2)\operatorname{artanh}y}
\right).
\end{equation}
The two quotients have removable singularities at zero and are interpreted as even power series. The normalization in \cite[Definition~3.19]{GGinfinite} uses the same $N_m$ and $a_m$, so its invariant is \eqref{eq:EK}. It is additive, vanishes on the standard sphere, and changes sign under orientation reversal. In particular using $\sigma_a^{-1}$ instead of $\sigma_a$ negates \eqref{eq:externalformula}. The first five exponents are $12,15,84,30,132$ \cite[Tables~I--II]{Toda}; coefficient extraction from \eqref{eq:rbclosed} gives
\[
(r_2,r_3,r_4,r_5,r_6)=\left(\frac1{5952},-\frac1{12192},
\frac{449}{54942720},-\frac{95033}{29712614400},
\frac{6649999}{20925344563200}\right).
\]
Multiplying by \eqref{eq:realizeddegree} and reducing the fractions gives
\begin{center}\small
\begin{tabular}{@{}rrrr@{}}\toprule
$n=4b+3$ & $k_0(b)$ & $k_0(b)r_b$ & $q_b$\\\midrule
$11$ & $12$ & $1/496$ & $496$\\
$15$ & $180$ & $-15/1016$ & $1016$\\
$19$ & $15120$ & $4041/32704$ & $32704$\\
$23$ & $453600$ & $-95033/65504$ & $65504$\\
$27$ & $59875200$ & $19949997/1048448$ & $1048448$\\\bottomrule
\end{tabular}\end{center}
The integer $q_b$ is the order of the displayed invariant value in $\Q/\Z$, namely its reduced denominator. This recovers \cite[Remark~6.6 and Table~3]{GGinfinite}; sign changes caused by clutching conventions do not affect the orders.

\begin{proposition}\label{prop:counts}
In dimensions $11$, $15$, $19$, $23$, and $27$, the numbers of oriented homotopy-sphere classes admitting strongly positive curvature are at least $496$, $1017$, $32704$, $65506$, and $1048448$, respectively, including the standard sphere. In dimensions fifteen and twenty-three this gives at least $509$ and $32753$, respectively, unoriented exotic diffeomorphism types.
\end{proposition}
\begin{proof}
Choose a realized degree-$k_0(b)$ transition $a_b$, and put $x_b=[\Sigma_{\rho_b,a_b}]$. Its pointwise powers give $jx_b$ for the same representation, so \cref{thm:A} applies. Formula \eqref{eq:externalformula} and the table show that $\mu(x_b)$ has order $q_b$. Hence the values $j\mu(x_b)$ for $0\leq j<q_b$ are distinct, and the classes with $j\neq0$ are nonstandard. Orientation reversal identifies at most $u$ and $-u$, so these values give at least $\lfloor q_b/2\rfloor$ unoriented exotic types.

The nonstandard order-two $\Sigma^{15}$ has zero $\mu_4$, so with either orientation it differs from every nonstandard sphere in that list. It adds one oriented class and one unoriented exotic type. The two nonzero classes $\pm\Sigma^{23}$ have order three. If either equaled $jx_5$, then $3\mu(jx_5)=0$. Since $\gcd(3,q_5)=1$, this forces $\mu(jx_5)=0$, hence $j=0$, contradicting its nonzero normal invariant. The same argument works after orientation reversal. These two classes add two oriented classes and one unoriented exotic type.
\end{proof}
The order $q_b$ of $\mu(x_b)$ divides the order of $x_b$ in $\Theta_{4b+3}$. The increases in dimensions fifteen and twenty-three are relative to the finite lists $jx_b$, $0\leq j<q_b$, in \cite[Table~3]{GGinfinite}.

\subsection{The transition image for \texorpdfstring{$\R^3\oplus\HH^2$}{R3 plus H2}}
For $\R^3\oplus\HH^2$ denote the conjugation-equivariant and invariant transition homomorphisms by
\[\mathcal C:\pi_3\mathcal G_1\to\Theta_{11},\qquad
\mathcal I:\pi_7S^3\to\Theta_{11}.
\]
To identify the second parameter group, write $w=\sqrt{1-|v|^2}z$ with $z\in S^7$; its quaternionic orbit is in $P=\HH P^1$. The orbit space is
\[B=(D^3\times P)/\{(v,p)\sim(v,p')\text{ for }v\in\partial D^3\},\qquad P=\HH P^1.
\]
For $p_0\in P$, the image $D_0$ of $D^3\times\{p_0\}$ is a contractible subcomplex. Its collapse is a homotopy equivalence and
\[B/D_0=(D^3\times P)/(\partial D^3\times P\cup D^3\times\{p_0\})=S^3\wedge P=S^7.
\]
Invariant maps are therefore parametrized by $\pi_7S^3$. Approximation in $\HH$, averaging, and radial normalization give smooth equivariant representatives and homotopies; approximation error below $1/2$ prevents zeros. Since $S^3$ is simply connected, based and unbased homotopy classes agree. Multiplication of transitions makes the displayed maps homomorphisms.

\begin{proposition}\label{prop:elevenimage}
The invariant transition homomorphism $\mathcal I$ is zero. The full compatible image for this representation is
\[\im\mathcal C+\im\mathcal I=2\Theta_{11}\subset\Theta_{11}\cong\Z/992.
\]
\end{proposition}
\begin{proof}
The evaluation sequence of the Hopf gauge group contains
\[\pi_4S^3\xrightarrow{\delta_4}\pi_7S^3\xrightarrow{j_*}\pi_3\mathcal G_1
\xrightarrow{\mathrm{ev}_*}\pi_3S^3\xrightarrow{\delta_3}\pi_6S^3.
\]
The based gauge group is homotopy equivalent to $\Omega^4S^3$. The connecting maps are Samelson products with the Hopf clutching generator \cite[Theorem~II.10]{Wockel}. Its Samelson square generates $\pi_6S^3=\Z/12$ \cite[Proposition~III.1]{Wockel}, and
\[\delta_4(\eta_3)=\pm\langle\iota_3,\iota_3\rangle\eta_6
\]
generates $\pi_7S^3=\Z/2\{\nu'\eta_6\}$ \cite[Proposition~5.8 and Table~I]{Toda}. The same nonzero composite is identified explicitly by Gray \cite[Section~2, p.~191]{Gray}, using the $2$-local convention and suppressed suspension indices specified on p.~190. Thus $j_*=0$, and evaluation identifies $\pi_3\mathcal G_1$ with $12\Z$.

For $c\in\pi_7S^3$ the local marked relation is
\begin{equation}\label{eq:gaugerelation}
\mathcal C(j_*c)+\mathcal I(c)=\pm\sigma_{7,3}(\Ad_*c,\gamma_{3,7}).
\end{equation}
Indeed use $U=\R^3\oplus\HH$ and the tube $e_\tau(q,u)=(\sqrt{1-|u|^2}q,\tau(q)u)$ with $\tau=\Id\oplus L$. The transitions $a(e_\tau(q,u))=qc(u)q^{-1}$ and $b(e_\tau(q,u))=c(u)$ represent the gauge-fiber and invariant top-cell classes. Their markings agree in the following coordinates. Write $u=(v,z)\in\R^3\oplus\HH$ and choose the basepoint in the projective hyperplane corresponding to the vanishing first quaternionic coordinate. The quotient tube has parameter and affine projective coordinates
\[(v,z)\longmapsto\left(v,\frac z{\sqrt{1-|v|^2-|z|^2}}\right).
\]
This is a diffeomorphism $\operatorname{int}D^7\to\operatorname{int}D^3\times\HH$, with inverse
\[(v,\zeta)\longmapsto\left(v,\frac{\sqrt{1-|v|^2}}{\sqrt{1+|\zeta|^2}}\zeta\right).
\]
The inverse has Jacobian determinant $(1-|v|^2)^2/(1+|\zeta|^2)^3>0$, so this change of coordinates preserves the product orientation. Collapsing the complement gives the same top-cell coordinate for both transitions. Their composition is \eqref{eq:Fconjugation}, so \cref{prop:plumbingcomparison} proves \eqref{eq:gaugerelation}. Its gauge-fiber term vanishes because $j_*=0$, and its plumbing term vanishes by \cref{cor:plumbing11}. Hence $\mathcal I=0$.

For the unique class $z_m\in\pi_3\mathcal G_1$ of evaluation $12m$, \eqref{eq:externalformula} gives
\[\mu_3(\mathcal C(z_m))=12m/5952=2m/992.
\]
The injective invariant $\mu_3$ identifies $\Theta_{11}$ with the subgroup generated by $1/992$. Its image is therefore exactly $2\Theta_{11}$.
\end{proof}
The conjugation-equivariant image itself is also recorded in \cite[Remarks~6.5--6.6]{GGinfinite}, with reference to \cite[Theorem~1.1 and Lemma~3.3]{DHZ11}. The additional assertion here is that the compatible invariant transitions do not enlarge it.

\begin{corollary}\label{cor:infinite}
In every dimension $n\geq11$ with $n\equiv3\pmod4$ and $n\not\equiv255\pmod{256}$ there is an exotic homotopy sphere admitting strongly positive curvature.
\end{corollary}
\begin{proof}
Choose a smooth transition of degree $k_0(b)$ as above, where $b=(n-3)/4$, and put $m=b+1$. The coefficient valuation and exponent bounds in \cite[Corollaries~5.5 and~4.5]{GGinfinite} are
\[
v_2(r_b)=\begin{cases}-2m,&m\text{ odd},\\-2m+1+v_2(m),&m\text{ even},\end{cases}
\qquad
\begin{aligned}
v_2(k_0(b))&\leq2b-2&& (b\geq2),\\
v_2(k_0(b))&\leq2b-5&& (b\geq5).
\end{aligned}
\]
The second line is the sharper bound when it applies. If $b$ is even, their sum is at most $-4$. For odd $b\geq5$, it is at most $v_2(b+1)-6$, which is negative when $b\not\equiv63\pmod{64}$. The remaining case $b=3$ has $k_0(3)r_3=-15/1016$. Consequently \eqref{eq:externalformula} is nonzero in $\Q/\Z$ throughout the stated range. The sphere is nonstandard, and \cref{thm:A} with invariant transition one gives strong positivity.
\end{proof}
\begin{corollary}\label{cor:finite-range}
For every $11\leq n<2^{16}$ with $n\equiv3\pmod4$, there is an exotic homotopy $n$-sphere admitting strongly positive curvature. If $n\equiv255\pmod{256}$ in this range, there are at least $(n-1)/2$ such unoriented exotic diffeomorphism types.
\end{corollary}
\begin{proof}
Corollary~\ref{cor:infinite} gives existence outside the residue class $255\pmod{256}$. In the remaining case write $n=4b+3$ and $m=b+1$. Then $b\equiv63\pmod{64}$ and $b<2^{14}$. Take a smooth conjugation-equivariant transition $a_b$ of slice degree $k_0(b)$ as in \cite[Proposition~4.3]{GGinfinite}, and put $x_b=[\Sigma_{\rho_b,a_b,1}]$. By \eqref{eq:externalformula}, $\mu(x_b)=k_0(b)r_b$ in $\Q/\Z$.

Galaz-Garc\'ia's finite computation, together with the primitive prime divisor in its proof, gives a prime $p\geq4m-1=n$ dividing the reduced denominator of $r_b$ \cite[Lemma~6.1 and proof of Proposition~6.2]{GGinfinite}. Every prime factor of $k_0(b)$ is at most $2b-1$ \cite[Corollary~4.5]{GGinfinite}. Thus $p$ divides the order $d$ of $\mu(x_b)$.

The pointwise powers $a_b^j$ represent $jx_b$, and Theorem~\ref{thm:A} applies to each. For $1\leq j\leq(n-1)/2$ the invariants $j\mu(x_b)$ are nonzero and distinct up to sign. Indeed, for two distinct indices $i,j$ in this range, both $|i-j|$ and $i+j$ lie strictly between $0$ and $d$. Since orientation reversal negates $\mu$, these powers give the asserted number of unoriented exotic types.
\end{proof}

\appendix
\section{A dual criterion for four-form corrections}
\label{app:dual}

The existence of a pointwise four-form correction is characterized by the following semidefinite alternative; see \cite{Rockafellar,BKM,BMpositive}.

Let $K\subset\Lambda^2TM$ be a smooth subbundle of positive rank. For the induced inner product, define the linear map
\[
w_x:\operatorname{Sym}^2(K_x)\to\Lambda^4T_xM,\qquad
w_x(\xi\otimes\xi)=\xi\wedge\xi.
\]
Polarization defines it because wedge product of bivectors is symmetric. Restriction of a four-form $\theta$ satisfies
\begin{equation}\label{eq:wedgeadjoint}
\tr((\theta|_{K_x})T)=\theta(w_xT).
\end{equation}
To relate $w_x$ to the Bianchi projection of Section~\ref{sec:intro}, extend $T$ by zero on $K_x^\perp$ to an operator $\widetilde T$ on $\Lambda^2T_xM$. Then
\[
w_x(T)=6\,\bB(\widetilde T)^\sharp .
\]
Indeed, for $T=\xi\otimes\xi$ the cyclic sum defining $\bB$ gives $\bB(\widetilde T)=\tfrac16\,\xi^\flat\wedge\xi^\flat$. Such tensors span $\operatorname{Sym}^2(K_x)$.

\begin{proposition}\label{prop:duality}
For a smooth symmetric form $B$ on $K$, there is a smooth four-form $\theta$ with $B+\theta|_K>0$ if and only if, at every $x$,
\begin{equation}\label{eq:dualtest}
\tr(B_xT)>0\qquad
\text{for every }0\neq T\geq0\text{ satisfying }w_xT=0.
\end{equation}
If $M$ is compact, the resulting positivity has a uniform lower bound.
\end{proposition}
\begin{proof}
At a fixed point let $\mathcal V=\operatorname{Sym}^2(K_x)$ with trace inner product, let $\mathcal L$ be the subspace of restrictions of four-forms, and let $\mathcal P$ be the open positive definite cone. If $B_x+\mathcal L$ misses $\mathcal P$, separation from an open convex set \cite[Section~11]{Rockafellar} gives a nonzero $T$ and a real $a$ such that
\[
\tr(T(B_x+L))\leq a\leq\tr(TP)\qquad
(L\in\mathcal L,\ P\in\mathcal P).
\]
Since $\mathcal L$ is linear, $T\perp\mathcal L$. Positive scaling of $P$ implies
$\tr(TP)\geq0$ for every $P>0$, and taking the scale to zero gives $\tr(TB_x)\leq0$. Thus $T\geq0$, while \eqref{eq:wedgeadjoint} gives $w_xT=0$, contradicting \eqref{eq:dualtest}.
Conversely, if $B_x+\theta_x|_{K_x}>0$ and $0\neq T\geq0$ with $w_xT=0$, then
$\tr(B_xT)=\tr((B_x+\theta_x|_{K_x})T)>0$.

Extend each pointwise correction smoothly in a local trivialization. Strict positivity persists on a neighborhood. For a subordinate locally finite partition of unity $\{\chi_i\}$, put $\theta=\sum_i\chi_i\theta_i$, as in \cite[Appendix~A.2]{BMpositive}. Then
$B+\theta|_K=\sum_i\chi_i(B+\theta_i|_K)>0$.
On compact $M$, its minimum on the unit sphere bundle of $K$ is positive.
\end{proof}

For a probability measure $\nu$ on the unit sphere $S(K_x)$, the moment
$T_\nu=\int\xi\otimes\xi\,d\nu(\xi)$ is positive semidefinite and has trace one. It annihilates all four-form corrections exactly when $w_xT_\nu=0$. Conversely every positive semidefinite trace-one operator has such a representation by its spectral decomposition. Consequently, there is a four-form $\theta$ with $B_x+\theta|_{K_x}>0$ if and only if there are no unit bivectors $\xi_i\in K_x$ and nonnegative weights $t_i$, with $\sum_i t_i=1$, satisfying
\[
\sum_i t_i\xi_i\wedge\xi_i=0,\qquad
\sum_i t_i B_x(\xi_i,\xi_i)\leq0.
\]
It suffices to consider at most $\operatorname{rank}K$ bivectors.

For a line generated by a decomposable bivector $\xi$, the identity $\xi\wedge\xi=0$ means a four-form cannot change $B(\xi,\xi)$. A nondecomposable generator has no such obstruction. In higher rank, several wedge squares may cancel, so checking only individual decomposable bivectors does not replace \eqref{eq:dualtest}.

\subsection*{Acknowledgments}
This work was partially supported by the National Key Research and Development Program of China (Grant No.~2024YFA1013201), the Natural Science Foundation of Chongqing (Grant No.~CSTB2024NSCQ-LZX0040), and the Special Project of Chongqing Municipal Science and Technology Bureau (Grant No.~2025CCZ015).

\subsection*{AI declaration}
ChatGPT was used as an auxiliary tool in preparing this manuscript.

\bigskip
\noindent\textsc{Mathematical Sciences Research Center,}\\
\textsc{Chongqing University of Technology, Chongqing 400054, China}\\
\textit{Email address:} \texttt{kefengliu@cqut.edu.cn}
\end{document}